\documentclass[11pt]{amsart}
\usepackage[margin=1in]{geometry}
\usepackage{amsmath,amsthm,amsfonts,latexsym,amssymb,physics}
\usepackage{comment}
\usepackage{amscd,verbatim,calc,graphics,graphicx,enumerate} 
\usepackage{dsfont}
\usepackage{amscd}
\usepackage{verbatim}
\usepackage[none]{hyphenat}
\usepackage{fancyhdr}
\usepackage{hyperref}
\usepackage[noadjust,nocompress]{cite}

\newcommand{\set}[1]{\left\{#1\right\}}
\newtheorem{theorem}{Theorem}[section]
\newtheorem{lemma}[theorem]{Lemma}
\newtheorem{proposition}[theorem]{Proposition}
\newtheorem{corollary}[theorem]{Corollary}

\theoremstyle{remark}
\newtheorem{remark}[theorem]{Remark}
\theoremstyle{definition}
\newtheorem{definition}[theorem]{Definition}
\newtheorem{assumption}[theorem]{Assumption}

\newtheoremstyle{named}{}{}{\itshape}{}{\bfseries}{.}{.5em}{\thmnote{#3}}
\theoremstyle{named}
\newtheorem*{namedtheorem}{Theorem}

\DeclareMathOperator{\sgn}{sgn}
\DeclareMathOperator{\EE}{\mathbb{E}}

\DeclareMathOperator{\RR}{\mathbb{R}}

\newcommand{\E}{\mathbb{E}}
\newcommand{\Prob}{\mathbb{P}}
\newcommand{\eps}{\varepsilon}
\newcommand{\ksine}{K_{\mathrm{sine}}}
\newcommand{\kgoesine}{K_{\mathrm{sine},1}}
\newcommand{\kgue}{K_{\mathrm{GUE}_n}}
\newcommand{\kgoe}{K_{\mathrm{GOE}_n,1}}
\newcommand{\herm}{\mathfrak{h}}
\newcommand{\wf}{\psi}
\renewcommand{\ip}[2]{\left\langle #1, #2 \right\rangle}

\DeclareMathOperator{\oeps}{S}
\DeclareMathOperator{\supp}{supp}

\def \R {\mathbb{R}}

\def \E {\mathbb{E}}
\def \P {\mathbb{P}}

\def \eps {\varepsilon}

\def \< {\langle}
\def \> {\rangle}
\def \^ {\widehat}

\def \diag {{\rm diag}}

\def \Prob {{\mathbb{P}}}

\def \supp {{\rm supp}}

\begin{document}
\title[Singular values spectrum of symmetric random matrices]{On a conjecture of Vu concerning the singular value spectrum of symmetric random matrices}

\author[K. Luh]{Kyle Luh}
\address{Department of Mathematics\\ University of Colorado\\ Campus Box 395\\ Boulder, CO 80309-0395\\USA}
\email{Kyle.Luh@colorado.edu}
\thanks{K. Luh has been partially supported by Simons Grant MP-TSM-00001988.}

\author[S. O'Rourke]{Sean O'Rourke}
\address{Department of Mathematics\\ University of Colorado\\ Campus Box 395\\ Boulder, CO 80309-0395\\USA}
\email{sean.d.orourke@colorado.edu}
\thanks{S. O'Rourke has been partially supported by NSF CAREER grant DMS-2143142.}

\author[C. Shearer]{Calum Shearer}
\address{Department of Mathematics\\ University of Colorado\\ Campus Box 395\\ Boulder, CO 80309-0395\\USA}
\email{calum.shearer@colorado.edu}

\begin{abstract}
	Let \(A_n\) be an \(n \times n\) symmetric random matrix whose entries on and above the diagonal are independent copies of a zero-mean, unit-variance, subgaussian random variable.  Answering a question of Vu, we prove that, with probability tending to \(1\) as the dimension \(n\) tends to infinity, \(A_n\) does not have repeated singular values.
\end{abstract}

\maketitle

\section{Introduction}
Let \(M_n\) be an \( n \times n\) random matrix whose entries are independent Rademacher (\(\pm 1\)) random variables, and let  \(M_n^{sym}\) be an \(n \times n\) random symmetric matrix whose entries on and above the diagonal are independent Rademacher random variables.
Fundamental questions about these two models have been the driving force behind combinatorial random matrix theory.

A particularly natural question, posed by the computer science community, is whether the eigenvalue spectrum of \(M_n^{sym}\) is simple\footnote{Actually, in Babai's original question, the model was the adjacency matrix of the Erd\H{o}s--R\'{e}nyi random graph model.}, meaning \(M_n^{sym}\) has \(n\) distinct eigenvalues.
This problem was open since the 1980s and finally resolved in the affirmative by Tao and Vu \cite{MR3666791}.
Since then the simplicity and the minimal gap size of \(M_n\), \(M_n^{sym}\), and related models have been investigated; we refer the reader to \cite{MR4416591,NTVsimple,ge2017eigenvalue,MR4235467,christoffersen2024eigenvalue, MR4164838} and references therein for an incomplete list.

A meaningful analogue of the simple spectrum question is whether the \emph{singular value} spectrum of \(M_n\) and \(M_n^{sym}\) are simple.
Both were posed as conjectures by Vu in his 2021 survey of progress in the combinatorial random matrix theory \cite{Vu2021Recent}.
For \(M_n\), the simplicity of the singular value spectrum was resolved by the authors and N. Christoffersen \cite{christoffersen2025gaps} and independently by Y. Han \cite{han2025simplicity}.
For \(M_n^{sym}\) the problem seems to be significantly more difficult for reasons we explain below.
Recent progress was made by Y. Han who showed that a \((1-\kappa)\) fraction of the singular values are simple for any fixed \(\kappa > 0\) \cite{han2025repeated}.

In this work, we resolve Vu's conjecture completely for \(M_n^{sym}\).
In fact, we show that the singular values of symmetric random matrices with subgaussian entries are simple with high probability.

\begin{namedtheorem}[Informal version of Theorem \ref{thm: main result}]
	Let \(A_n\) be an \(n \times n\) symmetric random matrix whose entries on and above the diagonal are independent copies of a subgaussian random variable with mean zero and unit variance.  Then with probability tending to one as the dimension \(n\) tends to infinity, the singular values of \(A_n\) are all distinct.
\end{namedtheorem}

We formally state our main result in Section \ref{sec:main-results} after introducing the necessary definitions and notation. 

\subsection{Comparison to the non-symmetric case}

For a symmetric matrix, the singular values are the absolute values of the eigenvalues, so a repeated singular value arises in exactly two ways: either \(A_n\) has a repeated eigenvalue or \(A_n\) has a pair of eigenvalues \(\lambda\) and \(-\lambda\).
Simplicity of the spectrum is known in this setting \cite{NTVsimple}, and hence the problem reduces to ruling out the second possibility.
This is a genuinely different question than in the non-symmetric case studied in \cite{christoffersen2025gaps,han2025simplicity}.
Indeed, ruling out \(\lambda_i = -\lambda_j\) involves working at both the \emph{microscopic} scale near the origin and at the \emph{macroscopic} scale when \(|\lambda_i|\) is larger.
Level repulsion says nothing about such a pair.
What one needs instead is a bound on
\begin{equation} \label{eq:twopoint-intro}
	\Prob \left( \sigma_{\min}(A_n - \lambda) \leq \varepsilon n^{-1/2}
	\ \wedge\ \sigma_{\min}(A_n + \lambda) \leq \varepsilon n^{-1/2} \right)
\end{equation}
which is strong enough to survive a union bound over a net of \(\lambda\)'s.
Here \(\sigma_{\min}(M)\) is the least singular value of the matrix \(M\).

Estimates of the form \eqref{eq:twopoint-intro} were obtained by Han \cite{han2025repeated}, building on the machinery Campos, Jenssen, Michelen and Sahasrabudhe developed for the least singular value of a random symmetric matrix \cite{camposlsv, MR4810062}.
Han's estimate, however, carries some restrictions near the origin and near the spectral edge.
We remove both restrictions.
For \(|\lambda|\) away from the origin, we use Han's method and exploit that the separation is comparable to \(\lambda\) itself to extend the method to the spectral edge.
Near the origin when \(\lambda\) is at the scale of the eigenvalue spacing and the two events become strongly correlated, this approach breaks down, and we introduce a different method based on universality and Dyson Brownian motion.

\subsection{Motivating applications}

Simplicity of the singular value spectrum is important in a number of applications. 
For example, simple singular values guarantee that the singular subspaces of \(A_n\) are all one dimensional.  This implies the singular vectors are well-defined up to sign.
This is important in many applications.  For example, Wedin's \(\sin \Theta\) theorem \cite{MR309968} (which is the singular space analogue of the Davis--Kahan \(\sin \Theta\) theorem \cite{MR264450}) controls the perturbation of a singular subspace of a matrix \(M\) under a perturbation by \(E\).
The resulting bound can be expressed in terms of the spectral norm \(\|E\|\) and the gap separating the corresponding singular value from the rest of the spectrum.
Simplicity is the qualitative prerequisite for obtaining a quantitative bound on the gap between singular values.
We do not pursue a quantitative gap here, but obtaining such a bound is a natural next question.

Another application concerns graph theory. 
Many algorithms represent the vertices of a graph by the rows of the eigenvector or singular vector matrix of its adjacency matrix.
In this way, two graphs may be compared by comparing their embeddings.
Such an embedding is only unique up to the symmetry group of the underlying decomposition, and the size of that group is governed by the multiplicities in the spectrum.
The graph alignment (or network alignment) problem is one such example.
Whenever the embedding is computed from the singular vectors one usually must require that the singular values be distinct.
For example, this assumption is relevant for the adjacency spectral embedding of Sussman, Tang, Fishkind and Priebe \cite{sussman2012consistent} and the body of work built on it \cite{athreya2018statistical}.

\subsection{Notation and assumptions}
All constants that appear in our results are independent of the dimension \(n\).

Asymptotic notation (e.g., \(o, O, \Omega, \lesssim\)) is used as \(n\) tends to infinity. We say that \(f(n) = O(g(n))\) if \(\abs{f(n)} \leq C g(n)\) for all \(n\) sufficiently large and for some constant \(C\) independent of \(n\). We also use the notation \(f(n) \lesssim g(n)\) to denote \(f(n) = O(g(n))\) when this is presentationally convenient. We say that \(f(n) = o(g(n))\) if \(\lim_{n\to\infty}f(n)/g(n) = 0\). We say that \(f(n) = \Omega(g(n))\) if \(f(n) \geq Cg(n)\) for sufficiently large \(n\) and for some constant \(C\) independent of \(n\).

For a vector \(v\), we let \(\norm{v}\) denote the 2-norm \(\norm{v} = \left(\sum_{i=1}^n v_i^2 \right)^{1/2}\) unless denoted otherwise. Similarly, the norm of a matrix is the induced 2-norm \(\norm{M} = \sup_{v\in S^{n-1}} \norm{Mv}\), where \(S^{n-1}\) is the unit sphere \( \left\{v\in \mathbb{R}^{n} \colon \norm{v}=1 \right\}\). If \(J = \left\{i_1,\dots, i_k \right\} \subset \left\{ 1,2,\dots, m \right\}\), then \(x_J\) denotes the vector \(x_J = (x_j)_{j \in J} \in \mathbb{R}^J\). \([n]\) denotes the discrete interval \(\{ 1,2,\dots ,n\}\).

We consider random variables that are real-valued and \emph{subgaussian}.

\begin{definition} \label{def:subgaussian}
	Let \(\zeta\) be a real-valued random variable with mean zero and unit variance. We define its subgaussian moment
	\begin{equation*}
		\norm{\zeta} := \sup_{p\geq1} p^{-1/2} \left(\mathbb{E} \abs{\zeta}^p\right)^{1/p}.
	\end{equation*}
	We say that \(\zeta\) is \emph{subgaussian} if \(\norm{\zeta} < \infty\). 
    For $B > 0$, we write  \( \zeta \in \Gamma_B\) if $\zeta$ is a real-valued random variable with mean zero, unit variance, and \(\norm{\zeta} \leq B\).
\end{definition}

\subsection{Main results} \label{sec:main-results}
Our main result is the following. 

\begin{theorem}[Main result]\label{thm: main result}
    Fix $B > 0$, and let $\zeta \in \Gamma_B$ (see Definition \ref{def:subgaussian} above). 
	Let \(A_n\) be an \(n\times n\) symmetric random matrix whose entries on and above the diagonal \(\set{A_{ij}}_{1\leq i \leq j \leq n}\) are independent copies of $\zeta$. 
    Then \(A_n\) has all distinct singular values with probability \(1-o(1)\), where the implied rate of convergence depends only on $\zeta$. 
\end{theorem}
We prove Theorem \ref{thm: main result} by combining the following two results, proven using different techniques.
\begin{lemma}[No small repeated singular values] \label{lem: singular gap near zero}
    Fix $B > 0$, let $\zeta \in \Gamma_B$, and let $A_n$ satisfy the assumption of Theorem \ref{thm: main result}. 
	Then the probability that \(A_n\) has a repeated singular value \( \sigma \in [0, \log^4(n)/\sqrt{n}]\) is \(o(1)\). 
\end{lemma}

\begin{lemma}[No large repeated singular values] \label{lem: singular gap bulk and edge}
	Fix $B > 0$, let $\zeta \in \Gamma_B$, and let $A_n$ satisfy the assumption of Theorem \ref{thm: main result}. 
    Fix \(\lambda \in [\log^4 n/\sqrt{n}, 5\sqrt{n}/2]\). Then for any \(\varepsilon >  0\) we have
	\begin{equation}
		\mathbb{P} \left( \sigma_{\text{min}}(A_n-\lambda) \leq \varepsilon n^{-1/2} \wedge   \sigma_{\text{min}}(A_n+\lambda) \leq \varepsilon n^{-1/2} \right) \lesssim n^{32}  \varepsilon^{4/3}  + e^{-c\sqrt{\lambda n^{1/2}}}
	\end{equation}
	where \(c>0\) depends only on \(B\). In particular, we have
	\begin{equation}
		\mathbb{P} \left(
		\text{There exists } \lambda \in \left [\frac{\log^4(n)}{\sqrt{n}}, \frac{5}{2} \sqrt{n} \right]  \colon \text{both } \lambda \text{ and } -\lambda \text{ are eigenvalues of } A_n
		\right)
		\lesssim n^{-c'\log(n)}
	\end{equation}
	for some \(c'\) depending only on \(B\). Together with eigenvalue simplicity \cite{NTVsimple}, this implies that the probability that \(A_n\) has a repeated singular value \(\sigma \in [\log^4(n)/\sqrt{n},5\sqrt{n}/2]\) is \(o(1)\).
\end{lemma}

The above two lemmas combined with, for example, the Bai-Yin law (\cite{Bai-Silverstein} Theorem 5.2) in order to bound the probability that there exists an eigenvalue of magnitude greater than \(\frac{5}{2} \sqrt{n}\) and results of Tao, Vu and Nguyen on simple spectra \cite{NTVsimple},\cite{MR3666791} yield Theorem \ref{thm: main result} immediately.

\begin{remark}
	In \cite{han2025repeated}, a version of Lemma \ref{lem: singular gap bulk and edge} is proven which states
	\begin{equation*}
		\mathbb{P}(\sigma_{\min}(A_n-\lambda) \leq \varepsilon n^{-1/2} \wedge \sigma_{\min}(A_n+\lambda) \leq \varepsilon n^{-1/2} ) \lesssim \varepsilon^2 + e^{-cn^{\sigma/2}},
	\end{equation*}
	achieving a higher power of \(\varepsilon\). However, this is proven for \(n^{\sigma-1/2} \leq  \abs{\lambda} \leq (2-\kappa)\sqrt{n}\) for fixed constants \(\sigma,\kappa>0\). We only need an exponent strictly greater than 1 on \(\varepsilon\) in order to union bound over \(O({n} \varepsilon^{-1})\) fixed locations and achieve the \(o(1)\) probability in Theorem \ref{thm: main result} and therefore do not aim for the optimal power of \(\varepsilon^2\).
\end{remark}

Throughout the paper, we work with the matrix $A_n$ from Theorem \ref{thm: main result}. 
We summarize this ensemble of real symmetric matrices (also known as Wigner matrices) in the following assumption. 
\begin{assumption}\label{def: matrix model}
    Fix $B > 0$, and let $\zeta \in \Gamma_B$.
	Let \(A_n\) be an \(n\times n\) symmetric random matrix whose entries on and above the diagonal \(\set{A_{ij}}_{1\leq i \leq j \leq n}\) are independent copies of $\zeta$. 
\end{assumption}

One could also consider the case where the diagonal entries of $A_n$ are allowed to have a  different distribution than the off-diagonal entries. 
In fact, most of our results extend fairly easily to this case. 
In the interest of presentation, we have avoided these types of technical generalizations. 

Throughout the proof, we will work with the matrix $A_n$ satisfying Assumption \ref{def: matrix model}.  
Unless otherwise stated, we order its eigenvalues as \(\lambda_1 \geq \lambda_2 \geq \dots \geq \lambda_n\). Similarly for its singular values, we use \(\sigma_1 \geq \sigma_2 \geq \dots \geq \sigma_n\). 

\subsection{Proof strategy and organization}

In view of the results of Tao, Vu and Nguyen on simple spectra \cite{NTVsimple},\cite{MR3666791}, in order to prove Lemmas \ref{lem: singular gap near zero} and \ref{lem: singular gap bulk and edge}, we only need to control the probability of the event there is some $5/2 \sqrt{n} \geq \lambda \geq 0$ such that $\lambda$ and $-\lambda$ are both eigenvalues of $A_n$. 
Our argument splits into two cases. When \(\lambda\) and \(-\lambda\) are sufficiently separated, we use techniques on two-location estimates of the form \eqref{eq:twopoint-intro} appearing in work of Han \cite{han2025repeated} which is based on techniques of Campos, Jenssen, Michelen and Sahasrabudhe \cite{camposlsv} for proving optimal least singular value bounds for symmetric matrices with subgaussian entries. 
We adapt these proof techniques to handle down to \(\lambda \geq \log^4(n)/\sqrt{n}\), improving on the previous best regime of \(\lambda \geq n^{\varepsilon}/\sqrt{n}\). 
We also extend the argument to handle the other extreme when \((2-\kappa)\sqrt{n} \leq \lambda \leq \frac{5}{2}\sqrt{n} \) for some constant \(\kappa\). This is covered in Section \ref{section:bulk+edge}. 
The results for \(\lambda \geq (2-\kappa)\sqrt{n}\) also require a shifted least singular value estimate, bounding \(\mathbb{P}\left(\sigma_{\min}(A_n - \lambda) \leq \varepsilon n^{-1/2}\right)\) for such \(\lambda\), which is the content of Lemma \ref{lem:lsv edge}. This requires routine modifications of results from \cite{camposlsv} and thus is deferred to Appendix \ref{appendix:bulkLSV}. 

When \(\lambda\) and \(-\lambda\) are close together the previously-discussed techniques do not appear to be viable. 
Instead, we use a universality argument based on Dyson Brownian motion and a comparison to the Gaussian Orthogonal Ensemble (GOE) in Sections \ref{sec:near0} and \ref{section:proof-of-small-sing-values}. While this type of argument tends to yield weaker probability bounds, when we are in the regime where \(0 \leq \lambda \leq \log^4(n)/\sqrt{n}\) there are fewer locations that we need to union bound over for our final result, so such techniques suffice. 
Portions of this part of the argument, such as Theorem \ref{thm:universality}, are slightly lengthy yet routine modifications of existing results in the literature, and so are deferred to Appendix \ref{sec:universalityproof}.

\section{Argument for \(\lambda \geq \log^4(n)/\sqrt{n}\)}\label{section:bulk+edge}
In this section, we use a bootstrapping technique as in \cite{camposlsv}. Note that this technique involves considering the final row of \(A\) as a random vector independent from its upper left minor. In order to be consistent with cited results, \(A\) will be considered as an \((n+1) \times (n+1)\) matrix, and its upper left \(n \times n\) minor will be denoted by \(A_n\).

The goal of this section is to prove Lemma \ref{lem: singular gap bulk and edge}. We begin with Section \ref{subsection: reduction to distance problem}, briefly recalling results from \cite{camposlsv} and \cite{han2025repeated} which allow us to reduce this problem to a distance problem and allow us to make certain assumptions about the least singular value of the minor, \(A_n\). We make brief remarks in places where a small modification or consideration is needed for the argument to hold when \(\log^4(n)/\sqrt{n} \leq \lambda < n^{\sigma} /\sqrt{n}\) or \(\lambda > (2-\kappa)\sqrt{n}\) for some (small) constants \(\sigma\) and \(\kappa\), as these are cases not covered in \cite{han2025repeated}. After this, we detail modifications needed to prove the key bootstrapping lemma, Theorem \ref{thm:bootstrapping}, along with full details of how these modifications propagate through the appropriate proofs.

In this section, for events \(\mathcal{E}\) and \(A\) we let \(\mathbb{P}^{\mathcal{E}}(A) := \mathbb{P}(A \wedge \mathcal{E})\). Similarly, for a random variable \(Y\), \(\mathbb{E}^{\mathcal{E}}(Y) := \mathbb{E}(Y \mathds{1}_{\mathcal{E}})\). For two quantities \(X,Y\) (both possibly depending on \(n\)), we write \(X \lesssim Y\) to mean that there exists a constant \(C\), depending only on the subgaussian moment \(B\), such that \(X \leq CY\). A random vector \(X \sim \text{Col}_n(\zeta)\) denotes a length \(n\) vector with entries i.i.d copies of \(\zeta\), and \(X'\) is an independent copy of \(X\). 
We write $A_n \sim \text{Sym}_n(\zeta)$ when $A_n$ is symmetric and its entries on and above the diagonal are independent copies of $\zeta$.  We use the coupling 
\[
A_{n+1} = \left(\begin{array}{cc} A_n & X \\ X^\top & a \end{array}\right)
\]
with $A_n, X, a$ mutually independent and $a \sim \zeta$.  We often use the shorthand \(\tilde{X}\) to denote \((X-X')_J\), which is \((X-X')\) restricted to a subset \(J\) chosen uniformly randomly according to some small parameter \(\mu > 0\). We do not consider \(\mu\) directly, but throughout assume it to be fixed at a small enough value so that cited theorems from \cite{camposlsv} and \cite{han2025repeated} hold.

For the auxiliary estimates below, we alllow $\log^4 n/(2 \sqrt{n}) \leq \lambda \leq 3 \sqrt{n}$.  This fixed margin allows removal of finitely many rows when the final shift is in the range of Lemma \ref{lem: singular gap bulk and edge}.  Inverse expressions are restricted to nonsingular shifts.  Singular matrices have exponentially small probability by Lemma \ref{lem:lsv edge}.  All constants may depend on a fixed parameter $p$ when it is present. 

\subsection{Reduction to distance problem}\label{subsection: reduction to distance problem}
The problem of repeated singular values reduces to a distance problem via the following, which is a modification of \cite[Proposition 5.1]{han2025repeated}:
\begin{proposition}[\cite{han2025repeated}, Proposition 5.1]\label{prop: reduction to distance problem}
	Let \(A_{n+1}, A_n, X\) have the preceding coupling, and let \(|\lambda_i|\leq 4 \sqrt{n}\) for $i=1,2$. For each fixed \(p>1\) there are $a_0, c, C > 0$ such that for $e^{-a_0 n}\leq \delta_1, \delta_2 \leq 1$,
	\begin{align}
		 & \mathbb{P}(\sigma_{min}(A_{n+1}-\lambda_i)\leq\delta_i n^{-1/2},i=1,2)\lesssim  n^9 \delta_1\delta_2+e^{-cn} \nonumber
		\\
		 & +\sup_{r_1,r_2\in\mathbb{R}}\mathbb{P}_{A_n,X}\left(
		\frac{|\langle (A_n-\lambda_i )^{-1}X,X\rangle-r_i|}{\|(A_n-\lambda_i )^{-1}X\|_2}\leq C\delta_i,i=1,2,\frac{\mu_1(\lambda_1)\mu_1(\lambda_2)}{n}\leq(\delta_1\delta_2)^{-p}
		\right), \label{eq:distance problem}
	\end{align}
	where \(\mu_1(\lambda_i):=\sigma_{1}((A_n-\lambda_i)^{-1})\) for both \(i=1,2\) and the constants depend only on $B$ and $p$.
\end{proposition}

\begin{proof}
	We record the changes needed outside the bulk in \cite[Section 5]{han2025repeated}.  Set $T_{ij} = \sqrt{n} \sigma_{min}(A_{n+1}^{(j)} - \lambda_i)$ where $A_{n+1}^{(j)}$ is the principal minor with row and column $j$ removed.  By \cite[Theorem 5.4]{han2025repeated}, outside probability $Ce^{-c n}$ every unit eigenvector has $|u_j| \geq b/\sqrt{n+1}$ on at least $31 (n+1)/32$ coordinates, for some fixed $b > 0$.  We apply this to eigenvectors nearest the two shifts.  If $T_{1j} T_{2j} \leq (\delta_1 \delta_2)^p$ on at least $(n+1)/4$ rows, then at least $3 (n+1)/16$ also have both coordinate bounds.  Averaging their indicators reduces the probability to a constant times a fixed-row probability, without a factor of $n+1$.  
	
	For that row, let $v_i$ be an eigenvector of the minor nearest $\lambda_i$.  The block eigenvector equation gives, on the full small-singular-value event and the coordinate bounds,
	\[
	|\langle v_i, X \rangle | \leq C (\delta_i + T_{ij}).
	\]
	Lemma \ref{lem:lsv edge} gives $\P(T_{ij} \leq t) \leq C n^9 t + C e^{-c n}$.  Thus, $\P(T_{ij} \leq (\delta_1 \delta_2)^p \leq C n^9 \delta_1 \delta_2 + C e^{-c n}$.  Otherwise, a product at most $(\delta_1 \delta_2)^p$ forces both $T_{ij} < 1$.  Cover this event by $O_p(\log^2(e/\delta_1 \delta_2))$ dyadic rectangles with upper endpoints $x_i$ and $x_1 x_2 \leq 4 (\delta_1 \delta_2)^p$.  Conditioning on the entire minor,  \cite[Theorem 5.6 and the eigenvector LCD estimate]{han2025repeated} bounds the scalar event at index $i$ by $C(\delta_i + x_i) + C e^{-c n}$.  Integrating against the other minor event bounds a rectangle by 
	\[
	C n^9 x_\ell (\delta_i + x_i) + C e^{-c n} , \quad \ell \neq i.
	\] 
	The minor's bad LCD event is added before conditioning.  If $x_i \geq \delta_i$ for some $i$, this is $C n^9 (\delta_1 \delta_2)^p + C e^{-c n}$.  Otherwise one ratio, say $x_2 /\delta_2$ is at most $2 (\delta_1 \delta_2)^{(p-1)/2}$.  Use $ i=1$ to get $C n^9 (\delta_1 \delta_2)^{(p+1)/2} + C e^{-c n}$.  
	Both powers absorb $\log^2(e/\delta_1 \delta_2)$ because $p > 1$.  The lower cutoff on $d$ makes the accumulated exceptional probabilities exponentially small.  
	
	On the complementary event, a positive fraction of rows have both coordinate bounds and $T_{1j} T_{2j} > (\delta_1 \delta_2)^p$.  The column distances $A_{n+1} - \lambda_i$ are then at most $C \delta_i$.  For a fixed row the exact distance is
	\[
	\frac{|\langle (A_n - \lambda_i)^{-1} X , X \rangle - (a - \lambda_i) |}{\sqrt{1 + \|(A_n - \lambda_i)^{-1} X\|_2^2}}.
	\] 
	Outside an event of probability at most $C e^{-c n}$, $\|A_n\| \leq 4 \sqrt{n}$ and $\|X\|_2 \geq b \sqrt{n}$ so the square root in the denominator is at most $C \|(A_n - \lambda_i)^{-1}X\|_2$.  Average over rows and over the independent $a$, then take the supremum.  The product condition gives the inverse-norm cutoff.  This proves \eqref{eq:distance problem}.
\end{proof}

Taking $\lambda_1 = \lambda$, $\lambda_2 = -\lambda$ and $\delta_1 = \delta_2 = \varepsilon$ reduces the problem to the remaining distance event.  The polynomial loss is harmless for the final union bound.  

Now, in order to control the right-hand side of \eqref{eq:distance problem}, we use the following proposition:
\begin{theorem}[\cite{han2025repeated},Theorem 6.1]\label{han6.1}
	Let \(\zeta\in \Gamma_B\) for some \(B>0\). Let \(A_n\) be any \(n\times n\) symmetric matrix such that the event \(\mathcal{E}\) holds and let \(X\sim \operatorname{Col}_n(\zeta)\) Consider two fixed locations \(\lambda_1,\lambda_2\in[-4\sqrt{n},4\sqrt{n}]\subset\mathbb{R}\).

	For each \(i=1,2\) denote by \(\mu_1(\lambda_i):=\sigma_{\operatorname{max}}\left((A_n-\lambda_i I_n)^{-1}\right)\). Let \(u \in S^{n-1}\) be a unit vector. Then, for any $s \geq 0$, \(t_1,t_2\in\mathbb{R}\) and \(\delta \in[e^{-c_*n/2},1]\) we have the following estimate:
	\begin{equation}\begin{aligned}\label{eq:dist-itheta}
			 & \mathbb{P}_X \left( \left| \left\langle (A_n-\lambda_i)^{-1}X,X \right\rangle-t_i\right|\leq \delta \mu_1(\lambda_i),\quad i=1,2, \langle X, u \rangle \geq s \right)
			\\
			 & \lesssim \delta^2 e^{-s} \int_{\{\theta\in\mathbb{R}^2: \norm{\theta} \leq \sqrt{2}/ \delta \}} I(\theta)^\frac{1}{2}d\theta+e^{-\Omega(n)},\end{aligned}
	\end{equation}
	where \(I(\theta)\) is defined as
	\begin{equation}\label{Itheta}
		I(\theta):=\mathbb{E}_{J,X_J,X_J'}\exp\left(\langle (X+X')_J,u\rangle-c\left\|\sum_{i=1}^2 \frac{\theta_i}{\mu_1(\lambda_i)}(A_n-\lambda_i)^{-1}(X-X')_J\right\|_2^2
		\right),
	\end{equation} where \(X'\sim\operatorname{Col}_n(\zeta)\) is independent of \(X\) and we take \(J\subseteq [n]\) to be a \(\mu\)-random set (i.e. each element belongs to \(J\) with probability \(\mu\)).
\end{theorem}
For our purposes, fix a unit vector $u$, set $s=0$ and sum the estimates for $u$ and $-u$.  The two closed half-spaces cover all of $\R^n$. The term \( \exp( \langle (X+X')_J , u \rangle )\) can be easily bounded in expectation by properties of subgaussian vectors, so we focus on bounding the other term in \(I(\theta)\) by showing that with sufficiently high probability the norm cannot be too small.

In Section \ref{subsec:largegap} we bound the probability of undercrowding in an interval of length \(O(\lambda)\), as later proofs will assume that there are sufficiently many eigenvalues in such an interval. In Section \ref{subsec:smallballbulk} we bound the probability that the norm appearing in \eqref{Itheta} is small. This in turn gives an upper bound on \(I(\theta)\) which can be used to bound the right-hand side of \eqref{eq:dist-itheta} and therefore the joint least-singular value bound for fixed \(\lambda\), which is then `bootstrapped' up to a power of epsilon greater than 1. This is the content of Sections \ref{subsec:bootstrapproof} and \ref{subsec:bootstrapping}. Finally, in Section \ref{subsec:bulkedgeUB} we union bound over values of \(\lambda\) in order to bound the probability that there is \emph{any} repeated singular value between \(\log^4(n)/\sqrt{n}\) and \(5\sqrt{n}/2\).

\subsection{Bounding the probability of a large gap in the spectrum of \(A\)}\label{subsec:largegap}
Recall the following set of quasi-randomness conditions from \cite{han2025repeated}, derived from those in \cite{camposlsv}. As in \cite{han2025repeated}, when describing these conditions we use the shorthand.
\begin{equation}\label{eq:X-tilde-linear-combo}
	\left[\theta \cdot A^{-1} \tilde{X}\right]  = \theta_1(A- \lambda)^{-1} \tilde{X}  + \theta_2 (A+\lambda)^{-1} \tilde{X}
\end{equation}
for \(\theta=(\theta_1,\theta_2) \in \RR^2\). Note that we have set \(\lambda_2 = - \lambda_1\) in the definitions from \cite{han2025repeated}, for ease of presentation and because our main theorem concerns repeated singular values of \(A\).
\begin{align*}
	\mathcal{E}_1 & = \set{\norm{A}_{\text{op}} \leq 4 \sqrt{n}} \\
	\mathcal{E}_2 & = \set{
	\mathbb{P}_{\tilde{X}} \left(
	\exists \theta \in \RR^2 \setminus \set{0}, \norm{\theta} \leq e^{c_*n} \colon \norm{\left[\theta \cdot A^{-1} \tilde{X}\right]} =1, \left[\theta \cdot A^{-1} \tilde{X}\right] \in \text{Comp}(\delta,\rho) \right)  \leq e^{-c_2 n}
	}                                                            \\
	\mathcal{E}_3 & = \set{
		D_{\alpha,\gamma}(v) \geq e^{c_3n} \text{ for all (unit) eigenvectors \(v\) of \(A\)}
	}                                                            \\
	\mathcal{E}_4 & = \set{
	\mathbb{P}_{\tilde{X}} (\hat{D}_{\alpha,\gamma,\mu}^{c_*}(
	(A-\lambda)^{-1}\tilde{X},(A+\lambda)^{-1}\tilde{X}) \leq e^{c_4n}
	)
	\leq e^{-c_4n}
	}
\end{align*}

Here, \(D_{\alpha,\gamma}(v)\) is defined in \cite{camposlsv} by
\begin{equation*}
	D_{\alpha,\gamma}(v) := \inf \set{
	\varphi>0 \colon \norm{\varphi v}_{\mathbb{T}} \leq \min
	\set{
		\gamma \varphi \norm{v}_2,\sqrt{\alpha n}
	}
	}
\end{equation*}

and \(\hat{D}_{\alpha,\gamma,\mu}^{c_*}\) is defined in \cite{han2025repeated} by
\begin{equation*}
	\hat{D}_{\alpha,\gamma,\mu}^{c_*}(v,w) := \min_{
		\substack{
			I \subset [n] \\
			\abs{I} \geq (1-2\mu)n
		}
	}
	\hspace{0.5em}
	\min_{
		\substack{
			\theta \in \mathbb{R}^2, \hspace{0.25em}
			\norm{\theta}_2 \leq e^{c_*n} \\
			\norm{\theta_1v_I+\theta_2 w_I}_2 \geq 1
		}
	}
	D_{\alpha,\gamma} \left(\frac{\theta_1v_I+\theta_2 w_I}
	{
		\norm{\theta_1v_I+\theta_2 w_I},
	}
	\right)
\end{equation*}
and \(\hat{D}_{\alpha,\gamma,\mu}^{c_*}(v,w) = e^{c_* n}\) in the case that there are no such \(I,\theta\) with \(\norm{\theta_1v_I+\theta_2 w_I} \geq 1\). \\

For a fixed deterministic shift in the prescribed range, let $\mathcal{E} = \mathcal{E}_1 \cap \mathcal{E}_2 \cap \mathcal{E}_3 \cap \mathcal{E}_4$, restricted to matrices for which both inverses exist.  The bulk statement \cite[Lemma 2.1]{han2025repeated} does not directly cover this range.  We verify the required extension in the following proof.

\begin{lemma} \label{lem:no large gap}
	Let \(A\) be a random matrix as in Assumption \ref{def: matrix model} with \(\zeta \in \Gamma_B\) for some \(B>0\). Let \(\frac{\log^4(n)}{2 \sqrt{n}} \leq \lambda < 3 \sqrt{n}\) and define \(\mathcal{E}_{\lambda}\) as the intersections of events
	\begin{align*}
		 & \set{ \text{number of eigenvalues of \(A\) in } \left[\frac{\lambda}{2}, \frac{3\lambda}{2} \right]  \geq c_2 \lambda \sqrt{n} } \wedge \\
		 & \set{ \text{number of eigenvalues of \(A\) in } \left[-\frac{3\lambda}{2}, -\frac{\lambda}{2} \right]  \geq c_2 \lambda \sqrt{n} }
	\end{align*}
	and the event \(\mathcal{E}(c_*, c_2,c_3,c_4,\alpha,\gamma,\mu)\).
	Then
	\begin{equation}\label{eq:large gap bound}
		\mathbb{P}(\mathcal{E}_{\lambda}^c) \leq 2 e^{-c \sqrt{\lambda n^{1/2}}}
	\end{equation}
	for a constant \(c\) and appropriately chosen constants \(c_*, c_2,c_3,c_4,c_5,\alpha,\gamma,\mu\) where all constants depend only on the subgaussian moment \(B\).
\end{lemma}

\begin{proof}
	Let $\mathcal{C}_\lambda$ denote the two counting events in the above statement.  We work with $A/\sqrt{n}$ and set $\ell= \lambda/\sqrt{n}$.  Choose
	\[
	E = \min\{\ell, 8/5\}, \quad \eta = \eta_0 \min\{\ell, 1\},
	\]  
	where $\eta_0 \leq 1/20$ is a sufficiently small fixed constant.  Then $[E-\eta/2, E+\eta/2] \subset[\ell/2, 3\ell/2]$, so that the center stays in a fixed compact subset of the bulk and $n \eta \asymp \lambda \sqrt{n}$.  The local counting estimate from \cite[Theorem 3.1]{erdoswegner} (see also \cite[Theorem 7.5 and Corollary 7.6]{han2025repeated}) gives
	\[
	\P(\mathcal{N}_\eta(E) < c n \eta) \lesssim e^{-c \sqrt{n \eta}}.
	\]
	Note that this theorem applies in our setting as $ n \eta \gtrsim \log^4 n$.  Applying the same argument 
	to $-E$ and decreasing $c_2$ gives $\P(\mathcal{C}_\lambda^c) \lesssim e^{-c \sqrt{\lambda \sqrt{n}}}$.  
	
	We now verify that $\P(\mathcal{C}_\lambda \cap \mathcal{E}^c) \lesssim e^{-c n}$.  The norm and eigenvector LCD conditions follow from \cite[Lemma 4.1]{camposlsv}.  Fix $A \in \mathcal{C}_\lambda$ with these conditions and both inverses defined.  Let $\lambda_j, \lambda_k$ be nearest to $\lambda, -\lambda$ with orthonormal eigenvectors $v_j, v_k$.  Then, $\lambda_j \in [\lambda/2, 3\lambda/2]$, $\lambda_k \in [-3 \lambda/2, -\lambda/2]$.  The matrix
	\[
	M = \left( \begin{array}{cc} |\lambda_j - \lambda|/(\lambda_j  - \lambda) & |\lambda_k + \lambda| / (\lambda_j + \lambda) \\
		|\lambda_j - \lambda|/(\lambda_k - \lambda) & |\lambda_k + \lambda|/(\lambda_k + \lambda) \end{array} \right)
	\]
	has diagonal entries of magnitude one and off-diagonal entries of magnitude at most $1/3$ so $|\det M| \geq 8/9$.  For $z \neq 0$, set $y_- = |\lambda_j - \lambda|(A - \lambda)^{-1} z$ and $y_+ = |\lambda_k + \lambda|(A+\lambda)^{-1} z$.  Projecting to the span of $v_j, v_k$, the two-coordinate determinant is $(\det M) \langle v_j, z\rangle \langle v_k, z\rangle$.  Subtracting the component of $y_+$ along $y_-$ does not change the determinant and then we apply the Cauchy-Schwarz inequality.  Since $\|y_{\pm}\| \leq \|z\|$, this shows that
	\[
	\sin \angle ((A-\lambda)^{-1} z, (A+\lambda)^{-1} z) \geq \frac{8 |\langle v_j, z \rangle \langle v_k, z\rangle|}{9 \|z\|^2}.  
	\] 
	For $z = \tilde{X}$, the $k=0$ case of \cite[Theorem 9.2]{camposlsv} gives, with $A$ fixed, 
	$\P_{\tilde{X}}(|\langle v, \tilde{X} \rangle| \leq t) \lesssim t$ for every unit eigenvector and $e^{-a_1 n} \leq t < 1$.  The tail bound on the norm of $\tilde{X}$ and a union bound therefore exclude a sine of an angle below $e^{-\kappa n/2}$ with conditional probability $C e^{-c n}$, by taking $t = e^{-hn }$ with $0 < h < \min(a_1, \kappa/8)$.  Here $\kappa$ is the constant in the exponent of \cite[Theorem 2.6]{han2025repeated}.
	
	Lemma \ref{lem:lsv edge} excludes $\|(A \pm \lambda)^{-1}\|    > e^{b n}$ with probability $C e^{- c n}$  for any sufficiently small fixed $b > 0$.  For a fixed non-zero $z$, the normalized vectors $u_{\pm} = (A \mp \lambda)^{-1} z/ \|(A \mp \lambda)^{-1} z\|$ satisfy 
	\[
	(A \mp \lambda) u_{\pm} = t_{\pm} z/\|z\|, \quad |t_{\pm}| \leq \|A \mp \lambda\| \leq 7 \sqrt{n}.
	\]
	These are the ranges of \cite[(2.11)]{han2025repeated}.  A coefficient vector $\theta$ with $\|\theta\| \leq e^{c_* n}$, when normalized, becomes $\beta_{\pm} = \theta_{\pm} \|(A \mp \lambda)^{-1} z\|$.  When $\|z\| \leq C \sqrt{n}$, the norm is at most $C \sqrt{n} e^{(c_* + b) n}$.  Choose $c_* + b < \kappa$ and $0 < c_4 < c_*/2$.  Thus, \cite[Theorem 2.6]{han2025repeated} applies to every bad restricted pair LCD outside the small angle event.  We integrate the fixed $z$ estimate over the possible $\tilde{X}$ and apply Markov's inequality to the conditional bad probability.  This proves $\mathcal{E}_4$ outside an exponentially unlikely set of matrices on $\mathcal{C}_\lambda$.  The same integration and Markov argument with \cite[Lemma 2.5]{han2025repeated} proves $\mathcal{E}_2$.  Replacing $z$ by $z/\|z\|$ changes the coefficients by at most $C \sqrt{n}$, which can be tolerated by reducing $c_*$.  Take the $\alpha, \gamma, \mu$ sufficiently small.  Finally,
	\[
	\P(\mathcal{E}_\lambda^c) = \P(\mathcal{C}_\lambda^c) + \P(\mathcal{C}_\lambda \cap \mathcal{E}^c) \lesssim e^{-c \sqrt{\lambda \sqrt{n}}}  + e^{-c n}.
	\]
	Decreasing $c$ gives \eqref{eq:large gap bound}.  Also choose $c_2$ small enough for the dimension restriction in \cite[Theorem 9.2]{camposlsv}.

\end{proof}
Note that henceforth, any time the constants \(c\), \(c_*, c_2,c_3,c_4,c_5,\alpha,\gamma,\mu\) appear, they will be fixed so that Lemma \ref{lem:no large gap} holds.

\subsection{Small ball probabilities}\label{subsec:smallballbulk}
Throughout this subsection, probabilities over $\tilde{X}$ are conditioned on a fixed matrix $A \in \mathcal{E}_\lambda$.  The term $\P(\mathcal{E}_\lambda^c)$ is added only after we have integrated out $A$.  

Let us introduce some notation that will be used in the remaining sections. Note that \((A-\lambda)\) and \((A+\lambda)\) have the same eigenvectors, and therefore so do \((A-\lambda)^{-1}\) and \((A+\lambda)^{-1}\). Moreover, the spectral theorem gives that \((A-\lambda)^{-1}\) has eigenvalues \(\frac{1}{\lambda_l-\lambda}\) and \((A + \lambda)^{-1}\) has eigenvalues \(\frac{1}{\lambda_l + \lambda}\), where \(\lambda_l\) is an eigenvalue of \(A\). Throughout our argument, we shall work in terms of the eigenvalues of spectrum of \(A\).

We define \(\lambda_j\) as the eigenvalue of \(A\) closest to \(\lambda\). Note that this maximizes \(\abs{\lambda_l-\lambda}^{-1}\) , so \(\abs{\lambda_j-\lambda}^{-1}\) is the largest singular value of \((A-\lambda)^{-1}\). Similarly, we define \(\lambda_k\) to be the eigenvalue of \(A\) closest to \(-\lambda\). In the following argument, we use spectral properties of \(A\) (including local law results) in order to bound the probability that there are no `sufficiently large' coefficients in the expansion of
\begin{equation}
	\norm{\left(s_1 \abs{\lambda_j-\lambda} (A-\lambda)^{-1} + s_2 \abs{\lambda_k+\lambda}(A+\lambda)^{-1} \right)\tilde{X}}^2, \label{eq: X tilde linear combo}
\end{equation}
in the basis of eigenvectors, given by
\begin{align}\label{eq:sv expansion}
	\norm{\left(s_1 \abs{\lambda_j-\lambda} (A-\lambda)^{-1} + s_2 \abs{\lambda_k+\lambda}(A+\lambda)^{-1} \right)\tilde{X}}^2 & = \sum_{l=1}^{n} \left(\frac{s_1 \abs{\lambda_j-\lambda}}{\lambda_l - \lambda} + \frac{s_2 \abs{\lambda_k+\lambda}}{\lambda_l+\lambda} \right)^2 \langle v_l, \tilde{X} \rangle^2,
\end{align}
for parameters \(s_1,s_2\) satisfying certain hypotheses.
Firstly, we wish to prove that at least one of the `dominant terms' (those with smallest denominators)
\begin{align}
	\frac{s_1 \abs{\lambda_j-\lambda}}{\lambda_j - \lambda} + \frac{s_2 \abs{\lambda_k+\lambda}}{\lambda_j+\lambda} \label{eq:lambda dom term}
\end{align}
or
\begin{align}
	\frac{s_1 \abs{\lambda_j-\lambda}}{\lambda_k - \lambda} + \frac{s_2 \abs{\lambda_k+\lambda}}{\lambda_k+\lambda} \label{eq:minus lambda dom term}
\end{align}
is not too small in absolute value, ensuring the quantity \eqref{eq: X tilde linear combo} has a low probability of being `too small'.

\begin{lemma} \label{lem:one large coeff}
	Fix \(s_1,s_2\) with either \(\abs{s_1} \geq 1\) or \(\abs{s_2} \geq 1\).  Define the events
	\begin{equation}
		\mathcal{E}_{(s_1,s_2)+} = \set{\abs{\frac{s_1 \abs{\lambda_j-\lambda}}{\lambda_j - \lambda} + \frac{s_2 \abs{\lambda_k+\lambda}}{\lambda_j+\lambda}} \geq \frac{1}{4}}
	\end{equation}
	and
	\begin{equation}
		\mathcal{E}_{(s_1,s_2)-} = \set{\abs{\frac{s_1 \abs{\lambda_j-\lambda}}{\lambda_k - \lambda} + \frac{s_2 \abs{\lambda_k+\lambda}}{\lambda_k+\lambda}} \geq \frac{1}{4}}.
	\end{equation}
	If \(\frac{\log^4(n)}{2\sqrt{n}} \leq \lambda \leq 3\sqrt{n}\) then

	\begin{equation}
		\mathbb{P}( (\mathcal{E}_{(s_1,s_2)+} \vee 	\mathcal{E}_{(s_1,s_2)-})^c ) \leq \mathbb{P}(\mathcal{E}_{\lambda}^c).
	\end{equation}
\end{lemma}

\begin{proof}
	We prove this by showing that
	\begin{equation*}
		\mathcal{E}_{\lambda}
		\subset \mathcal{E}_{(s_1,s_2)+} \vee 	\mathcal{E}_{(s_1,s_2)-}
	\end{equation*}
	Define
	\begin{equation*}
		M =
		\begin{pmatrix}
			\frac{ \abs{\lambda_j-\lambda}}{\lambda_j - \lambda} & \frac{ \abs{\lambda_k+\lambda}}{\lambda_j+\lambda} 			\vspace{0.5em} \\
			\frac{\abs{\lambda_j-\lambda}}{\lambda_k - \lambda}  & \frac{ \abs{\lambda_k+\lambda}}{\lambda_k+\lambda}
		\end{pmatrix}
	\end{equation*}
	and
	\begin{equation*}
		\begin{pmatrix}
			a \\ b
		\end{pmatrix}
		= M
		\begin{pmatrix}
			s_1 \\
			s_2
		\end{pmatrix}.
	\end{equation*}
	If \(\mathcal{E}_{(s_1,s_2)+}^c \wedge \mathcal{E}_{(s_1,s_2)-}^c\) occurs, then \(\abs{a},\abs{b} < 1/4\).  We show that this cannot be the case. We bound \(\norm{M^{-1}}_{\text{op}}\) and use this to show that \((a\ b)^T\) cannot be too small in norm. First we claim that \(\abs{\det(M) } \geq 3/4\). Indeed, we see that (noting that \(M\) has diagonal entries \(\pm 1\))
	\begin{equation*}
		\abs{\det(M) } = \abs{ \pm 1 - \frac{ \abs{\lambda_k+\lambda} \abs{\lambda_j - \lambda}}{(\lambda_j+\lambda)(\lambda_k-\lambda)} }
	\end{equation*}
	If \(\abs{\det(M) } < 3/4\), then
	\begin{align*}
		         & \frac{ \abs{\lambda_k+\lambda} \abs{\lambda_j - \lambda}}{\abs{\lambda_j+\lambda}\abs{\lambda_k-\lambda}} \geq \frac{1}{4}                                     \\
		\implies & \frac{\abs{\lambda_j-\lambda}}{\abs{\lambda_j+\lambda}} \geq \frac{1}{2}  \text{ or } \frac{\abs{\lambda_k+\lambda}}{\abs{\lambda_k-\lambda}} \geq \frac{1}{2} \\
		\implies & \abs{\lambda_j+\lambda} \leq 2 \abs{\lambda_j-\lambda} \text{ or } \abs{\lambda_k-\lambda} \leq 2 \abs{\lambda_k + \lambda}                                    \\
		\implies & \lambda_j \leq \frac{\lambda}{3} ,\lambda_k \geq - \frac{\lambda}{3}, \lambda_j \geq 3 \lambda,   \text{ or } \lambda_k \leq -3\lambda.
	\end{align*}
	However, each case implies that either \(\left[\frac{\lambda}{2}, \frac{3\lambda}{2} \right]\) or \(\left[-\frac{3\lambda}{2}, -\frac{\lambda}{2} \right]\) has no eigenvalues, due to the definitions of \(\lambda_j\) and \(\lambda_k\) as being the closest eigenvalues to \(\lambda\) and \(-\lambda\) respectively. However, this cannot be the case if \(\frac{\log^4(n)}{2 \sqrt{n}} \leq \lambda \leq 3\sqrt{n}\) and \(\mathcal{E}_{\lambda}\) holds.

	Now, recall that
	\begin{equation*}
		M^{-1} =  \frac{1}{\det(M)}
		\begin{pmatrix}
			\frac{ \abs{\lambda_k+\lambda}}{\lambda_k+\lambda}   & -\frac{ \abs{\lambda_k+\lambda}}{\lambda_j+\lambda} 			\vspace{0.5em} \\
			-\frac{\abs{\lambda_j-\lambda}}{\lambda_k - \lambda} & \frac{ \abs{\lambda_j-\lambda}}{\lambda_j - \lambda}
		\end{pmatrix}
	\end{equation*}
	All entries of the cofactor matrix are bounded in absolute value by \(1\), so it has Frobenius norm (and therefore operator norm) bounded by \(2\). Therefore \[\norm{M^{-1}}_{op} \leq \frac{2}{\abs{\det(M)}}  \leq \frac{4}{3}(2) = 8/3\]

	Now, note that by assumption on \(s_1\) and \(s_2\), \(s_1^2 + s_2^2 \geq 1\). Therefore
	\begin{equation*}
		1 \leq \norm{\begin{pmatrix}
				s_1 \\
				s_2
			\end{pmatrix}} = \norm{M^{-1} \begin{pmatrix}
				a \\
				b
			\end{pmatrix}} \leq \frac{8}{3} \norm{\begin{pmatrix}
				a \\
				b
			\end{pmatrix}}
	\end{equation*}
	and so \begin{equation*}
		\norm{\begin{pmatrix}
				a \\ b
			\end{pmatrix}} \geq \frac{3}{8}.
	\end{equation*}
	This implies that \(\max \set{|a|,|b|} \geq \frac{3}{8\sqrt{2}} > \frac{1}{4}\), so that either \(\mathcal{E}_{(s_1,s_2)+}\) or \(\mathcal{E}_{(s_1,s_2)-}\) occurs.
\end{proof}
Next, we apply the above lemma to bound the probability that \(\left[(s_1,s_2) \cdot A^{-1} \tilde{X}\right]\) is small in norm.
\begin{lemma} \label{lem:small ball hard}
	Suppose that \(\frac{\log^4(n)}{2 \sqrt{n}} \leq \lambda < 3 \sqrt{n}\). Let \(\tilde{X}\) be distributed as \((X-X')_J\) where \(X, X' \sim\operatorname{Col}_n(\zeta)\) and are independent, and \(J\) is a \(\mu\)-random subset of \([n]\). Then for all \(s_1,s_2\) such that \(\abs{s_1} \geq 1\) or \(\abs{s_2}\geq1\)  and \(s\) such that \(e^{-cn} \leq s \leq 1\),
	\begin{equation}
		\mathbb{P}_{\tilde{X}} \set{\norm{\left(s_1 \abs{\lambda_j-\lambda} (A-\lambda)^{-1} + s_2 \abs{\lambda_k+\lambda}(A+\lambda)^{-1} \right)\tilde{X}} \leq s} \lesssim s  \label{eq:hard small ball prob}.
	\end{equation}
\end{lemma}

\begin{proof}
	Let \(\chi\) denote the quantity \(\norm{\left(s_1 \abs{\lambda_j-\lambda} (A-\lambda)^{-1} + s_2 \abs{\lambda_k+\lambda}(A+\lambda)^{-1} \right)\tilde{X}}\).
	We may work on the event \(\mathcal{F}=\mathcal{E}_{(s_1,s_2)+} \vee 	\mathcal{E}_{(s_1,s_2)-}\), as this is implied by the event \(\mathcal{E}_{\lambda}\). We use the expansion
	\begin{align*}
		\chi^2 = \sum_{l=1}^{n} \left(\frac{s_1 \abs{\lambda_j-\lambda}}{\lambda_l - \lambda} + \frac{s_2 \abs{\lambda_k+\lambda}}{\lambda_l+\lambda} \right)^2 \langle v_l, \tilde{X} \rangle^2
	\end{align*}
	Choose \(\alpha\) to be the index such that if \(\mathcal{E}_{(s_1,s_2)+}\) occurs then \(\alpha=j\), and if \(\mathcal{E}_{(s_1,s_2)-}\) occurs then \(\alpha=k\), so that \(\lambda_{\alpha}\) corresponds to the eigenvector whose corresponding coefficient in the eigenvalue expansion is greater than \(1/4\), whose existence is guaranteed by intersecting with the event \(\mathcal{F}\) and Lemma \ref{lem:one large coeff}. Then
	\begin{align*}
		\chi^2 & \geq \left(\frac{s_1 \abs{\lambda_j-\lambda}}{\lambda_{\alpha} - \lambda} + \frac{s_2 \abs{\lambda_k+\lambda}}{\lambda_{\alpha}+\lambda} \right)^2 \langle v_{\alpha}, \tilde{X} \rangle^2 \\
		       & \geq \frac{1}{16}\langle v_{\alpha} , \tilde{X} \rangle^2.
	\end{align*}
	Therefore \(\chi \leq s\) implies that \(\langle v_{\alpha},\tilde{X} \rangle^2 \leq 16s^2 \), so \(|\langle v_{\alpha},\tilde{X} \rangle| \leq 4s\). Now let us apply \cite{camposlsv}, Theorem 9.2 (with \(k=0, \varepsilon=4s, s\geq e^{-cn}\)) to obtain
	\begin{align*}
		\mathbb{P}^{\mathcal{E}}_{\tilde{X}} \set{\norm{\left(s_1 \abs{\lambda_j-\lambda} (A-\lambda)^{-1} + s_2 \abs{\lambda_k+\lambda}(A+\lambda)^{-1} \right)\tilde{X}} \leq s}
		 & \leq \mathbb{P}_{\tilde{X}} \left(|\langle v_{\alpha},\tilde{X} \rangle| \leq 4s \right) \lesssim s.
	\end{align*}
	Note that the hypotheses of the cited theorem hold because on \(\mathcal{E}\) we have that \(D_{\alpha,\gamma}(v_{\alpha}) \geq \varepsilon^{-1}\).
\end{proof}

The following lemma uses the existence of eigenvalues in \([\lambda/2, 3\lambda/2]\) guaranteed by the event \(\mathcal{E}\) in order to show that the rest of the terms in \(\eqref{eq:sv expansion}\) cannot sum to be something too small.

\begin{lemma}\label{lem:small ball soft}
	Let \(\frac{\log^4(n)}{2 \sqrt{n}} \leq \lambda < 3 \sqrt{n}\) and \(s_1,s_2\) with \(\abs{s_1s_2} \geq 1\). Take \(s\) such that
	\[e^{-cn} \leq s \leq  \frac{2\sqrt{\abs{\lambda_j-\lambda}\abs{\lambda_k+\lambda)}}}{3\abs{\lambda_L \pm \lambda}} ,\]
	where \(\lambda_L\) is an eigenvalue in $[\lambda/2, 3\lambda/2]$ that maximizes \(\abs{\lambda_L - \lambda}\) if \(\abs{s_1 (\lambda_j-\lambda)}\) is larger than \(\abs{s_2 (\lambda_k+\lambda)}\), and is an eigenvalue in $[-3\lambda/2, -\lambda/2]$ that maximizes \(\abs{\lambda_L+ \lambda}\) otherwise.  Then there exists a constant \(c_{\ref{lem:small ball soft}}\) depending only on \(B\) such that
	\begin{equation}
		\mathbb{P}_{\tilde{X}} \set{\norm{\left(s_1 \abs{\lambda_j-\lambda} (A-\lambda)^{-1} + s_2 \abs{\lambda_k+\lambda}(A+\lambda)^{-1} \right)\tilde{X}} \leq s} \lesssim s e^{-c_{\ref{lem:small ball soft}} \lambda \sqrt{n}}\label{eq:soft constraint small ball prob}.
	\end{equation}
\end{lemma}

\begin{proof}
	Again, let
	\[
		\chi  = \norm{\left(s_1 \abs{\lambda_j-\lambda} (A-\lambda)^{-1} + s_2 \abs{\lambda_k+\lambda}(A+\lambda)^{-1} \right)\tilde{X}}
	\]
	As per the proof of Lemma \ref{lem:small ball hard}, when intersecting with \(\mathcal{E}_{\lambda}\), \(\chi \leq s\) implies that \(|\langle v_{\alpha},\tilde{X} \rangle| \leq 4s\). However, our further assumption on the range of \(s\) will allow us to apply \cite{camposlsv}, Theorem 9.2 with \(k\) on the order of \(\lambda \sqrt{n}\).

	Assume without loss of generality that \(\abs{s_1 (\lambda_j-\lambda)} \geq \abs{s_2 (\lambda_k+\lambda)}\): the other case is similar but interchanging eigenvalues near \(\lambda\) with those near \(-\lambda\). We wish to show that \(\frac{s_1 \abs{\lambda_j-\lambda}}{\lambda_l - \lambda}\)  is not cancelled out by \(\frac{s_2 \abs{\lambda_k+\lambda}}{\lambda_l+\lambda}\) for sufficiently many eigenvalues \(l\), chosen close to \(\lambda\). \\

	Define the index set \(I\) so that \(l \in I\) if \(\lambda_l \in \left[\frac{\lambda}{2}, \frac{3\lambda}{2}\right]\). Then we have
	\begin{align*}
		l \in I \implies & \abs{\lambda_l+\lambda} \geq 3 \abs{\lambda_l - \lambda}                                                                                                                                                                                \\
		\implies         & \abs{\frac{s_1 \abs{\lambda_j-\lambda}}{\lambda_l - \lambda} + \frac{s_2 \abs{\lambda_k+\lambda}}{\lambda_l+\lambda}} \geq \abs{s_1 (\lambda_j-\lambda)} \abs{\frac{1}{ \abs{\lambda_l-\lambda}} - \frac{1}{3 \abs{\lambda_l-\lambda}}} \\
		                 & \geq \frac{2}{3} \frac{\abs{s_1 (\lambda_j-\lambda)}}{\abs{\lambda_l-\lambda}}
	\end{align*}
	It follows that
	\begin{align*}
		\chi \leq s & \implies \sum_{l \in I} \left(\frac{2}{3} \frac{\abs{s_1 (\lambda_j-\lambda)}}{\abs{\lambda_l-\lambda}}\right)^2 \langle v_l, \tilde{X} \rangle^2 \leq  \sum_{l \in I}\left(\frac{s_1 \abs{\lambda_j-\lambda}}{\lambda_l - \lambda} + \frac{s_2 \abs{\lambda_k+\lambda}}{\lambda_l+\lambda}\right)^2 \langle v_l, \tilde{X} \rangle^2 \leq s^2,
	\end{align*}
	and so
	\begin{align*}
		\min_{l \in I}\left( \frac{2}{3} \frac{\abs{s_1 (\lambda_j-\lambda)}}{\abs{\lambda_l-\lambda}}\right)^2 \sum_{l \in I}  \langle v_l, \tilde{X} \rangle^2 \leq s^2,
	\end{align*}
	Therefore, if \(s\) satisfies
	\begin{equation}
		s \leq \min_{l \in I} \frac{2}{3} \frac{\abs{s_1 (\lambda_j-\lambda)}}{\abs{\lambda_l-\lambda}}  \label{eq:initial s bound}
	\end{equation}
	we have that
	\begin{equation*}
		\sum_{l \in I} \langle v_l, \tilde{X} \rangle^2 \leq 1.
	\end{equation*}
	We reformulate \eqref{eq:initial s bound} to accommodate for both the case where we consider the interval \([\lambda/2,3\lambda/2]\) and the case where we consider \([-3\lambda/2,-\lambda/2]\). Observe that due to the fact that \(\abs{s_1s_2} \geq 1\), we have that in the case \(\abs{s_1 (\lambda_j-\lambda)} \geq \abs{s_2 (\lambda_k+\lambda)}\).
	\begin{equation}
		\frac{\abs{s_1 (\lambda_j-\lambda)}}{\abs{\lambda_l-\lambda}}
		\geq
		\frac{\sqrt{|s_1 s_2| \abs{\lambda_j-\lambda}\abs{\lambda_k+\lambda} } }{\abs{\lambda_l-\lambda}}
		\geq
		\frac{\sqrt{ \abs{\lambda_j-\lambda}\abs{\lambda_k+\lambda} }}{\abs{\lambda-\lambda_l}}
		\label{eq:eliminating s1s2}
	\end{equation}
	and that the same argument holds in the case that \(\abs{s_2 (\lambda_k+\lambda)} \geq \abs{s_1 (\lambda_j-\lambda)}\) with the same bound as in \eqref{eq:eliminating s1s2} on \(\frac{\abs{s_2 (\lambda_k+\lambda)}}{\abs{\lambda_l+\lambda}} \)  except that the denominator is replaced by \(\abs{\lambda+\lambda_l}\). It follows that \eqref{eq:initial s bound} may be replaced by the stronger condition that
	\begin{equation}
		e^{-cn} \leq s \leq  \frac{2\sqrt{\abs{\lambda_j-\lambda}\abs{\lambda_k+\lambda}}}{3\abs{\lambda_L \pm \lambda}}, \label{eq: s bound}
	\end{equation} where \(L\) is the index \(l \in I\) that maximizes \(\abs{\lambda \pm \lambda_l}\), depending on which case we are in.

	Therefore we can conclude that when \(s\) satisfies \eqref{eq: s bound}, we have
	\begin{align*}
		\chi \leq s \implies\set{ \abs{\langle v_{\alpha}, \tilde{X} \rangle} \leq 4s \quad \text{and} \quad \sum_{l \in I} \langle v_l, \tilde{X} \rangle^2 \leq 1}.
	\end{align*}

	On $\mathcal{E}_\lambda$, initially $|I| \geq c_2 \lambda \sqrt{n}$.  Remove $v_\alpha$ if it is in the list and retain $q = \lfloor c_2 \lambda \sqrt{n}/2 \rfloor$ vectors.  For sufficiently small $c_2$ and large $n$, $q \asymp \lambda \sqrt{n}$, $q \leq c \alpha n$ and $1 \leq cq$ as required in \cite[Theorem 9.2]{camposlsv}.  Rename the retained set $I$.  Therefore,
	\begin{align*}
		\mathbb{P}_{\tilde{X}}^{\mathcal{E}_{\lambda}} & \set{\norm{\left(s_1 \abs{\lambda_j-\lambda} (A-\lambda)^{-1} + s_2 \abs{\lambda_k+\lambda}(A+\lambda)^{-1} \right)\tilde{X}} \leq s}                                 \\
		                                               & \leq \mathbb{P}_{\tilde{X}}^{\mathcal{E}_{\lambda}} \set{ |\langle v_\alpha, \tilde{X} \rangle| \leq 4s \text{ and } \sum_{l \in I} \langle v_l, \tilde{X} \rangle^2 \leq 1 } \\
		                                               & \lesssim s e^{-c_{\ref{lem:small ball soft}} \lambda \sqrt{n}},
	\end{align*}
	where \(c_{\ref{lem:small ball soft}}\) is defined to be of \(c_2c\), where \(c\) is the constant appearing in the statement of the cited theorem.
\end{proof}

\subsection{Proving the bootstrapping lemma}\label{subsec:bootstrapproof}

\begin{theorem} \label{thm:bootstrapping}
	Let \(\frac{\log^4(n)}{2 \sqrt{n}} \leq \lambda < 3 \sqrt{n}\)  and fix $p > 1$. 
	For $e^{-c_0 n} \leq \delta, \varepsilon \leq 1$, where $c_0 > 0$ is sufficiently small,
	\begin{align}
		 & \EE_A \sup_{r_1,r_2 \in \mathbb{R}} \mathbb{P}_X \left( \frac{\abs{\langle (A-\lambda)^{-1}X,X \rangle -r_1}}{\abs{\lambda-\lambda_j}} \leq \delta, \frac{\abs{\langle (A+\lambda)^{-1}X,X \rangle -r_2}}{ \abs{\lambda+\lambda_k}} \leq \delta, \frac{1}{\abs{\lambda_j-\lambda}\abs{\lambda_k+\lambda}n} \leq \varepsilon^{-2p}\right) \nonumber             \\
		\hfill \nonumber                                                                                                                                                                                                                                                                                                                                                  \\
		 & \lesssim \delta^{4/3} + \delta^2 n^{16/9}  \EE_A \left[ \left( \frac{1}{n\abs{\lambda_j-\lambda}\abs{\lambda_k+\lambda}} \right)^{9/10}  \mathds{1}\left\{\frac{1}{n\abs{\lambda_j-\lambda}\abs{\lambda_k+\lambda}} \leq \varepsilon^{-2p}\right\} \right]^{80/81} + \delta^{2/9} e^{-c_{\ref{lem:small ball soft}} \lambda \sqrt{n}} \label{eq:bootstrapping} \\
		 & + \mathbb{P}(\mathcal{E}_{\lambda}^c) + e^{-c n} \nonumber
	\end{align}
	with implied constant depending only on \(B\) and $p$.
\end{theorem}

\begin{proof}
	Fix $A \in \mathcal{E}_\lambda$.  Apply Theorem \ref{han6.1} with threshold 0 for $u$ and $-u$.  Up to a factor of two, the conditional probability of interest is bounded by
	\begin{equation}
		\delta^2 \int_{\norm{\theta} \leq \sqrt{2}/\delta} \sqrt{I(\theta_1,\theta_2)} \, d\theta + e^{-\Omega(n)}
	\end{equation}
	where
	\begin{equation*}
		I(\theta_1,\theta_2) = \mathbb{E}_{J,X_J,X_J'} \exp \left( \langle (X+X')_J,u \rangle - c \norm{ \left(\theta_1 \abs{\lambda_j - \lambda}(A-\lambda)^{-1} + \theta_2 \abs{\lambda_k+\lambda}(A+\lambda)^{-1} \right)(X-X')_J}^2 \right).
	\end{equation*}
	All probabilities in the calculation below are conditioned on this fixed $A$.
	
	Let us define
	\begin{align*}
		\tilde{X} & := (X-X')_J                                                                                                                       \\
		v         & := \left(\theta_1 \abs{\lambda_j - \lambda}(A-\lambda)^{-1} + \theta_2 \abs{\lambda_k+\lambda}(A+\lambda)^{-1} \right) \tilde{X}.
	\end{align*}

	We split the region of integration \(\norm{\theta} \leq \sqrt{2}/\delta\) into the following sub-regions:
	\begin{align*}
		 & R_1 = \set{(\theta_1,\theta_2) \colon \abs{\theta_1 }, \abs{\theta_2} \leq 1}                                                                                                                                      \\
		 & R_2 = \set{(\theta_1,\theta_2) \colon\abs{\theta_1} \leq 1, 1 \leq \abs{\theta_2} \leq \sqrt{2}/ \delta} \cup \set{(\theta_1,\theta_2) \colon 1 \leq \abs{\theta_1} \leq \sqrt{2}/ \delta, \abs{\theta_2} \leq 1 } \\
		 & R_3 = \set{(\theta_1,\theta_2) \colon 1 \leq \abs{\theta_1} \leq \sqrt{2}/ \delta \text{ and }  1 \leq \abs{\theta_2} \leq \sqrt{2}/ \delta}
	\end{align*}
	where each of these sets is intersected with the disk \(\norm{\theta} \leq \sqrt{2}/\delta\).  
	Firstly, the integral of \(\sqrt{I(\theta_1,\theta_2)}\) over \(R_1\) integrates to \(O(1)\) by application of H\"{o}lder's inequality and \cite{highdimprob}, Proposition 2.6.1 along with properties of subgaussian random variables showing that \(\mathbb{E} e^{\langle (X+X')_J,u\rangle} = O(1)\), with the implied constant dependent only on the subgaussian moment \(B\). \\
	For the integral of over \(R_3\),  we can use H\"{o}lder's inequality with \(\frac{8}{9} + \frac{1}{9} = 1\) to decouple:
	\begin{equation*}
		\EE_{\tilde{X}} \left(\exp\left( \langle (X+X')_J , u \rangle \right) \exp\left(-c \norm{v}^2\right) \right)  \lesssim \EE_{\tilde{X}} \exp\left( 9 \langle (X+X')_J , u \rangle \right)^{1/9} \EE _{\tilde{X}}\exp\left(-9c \norm{v}^2/8\right)^{8/9}
	\end{equation*}

	Now,  we let \(c' = \frac{9}{8}c\). As above, \(\EE e^{9\langle (X+X')_J,u \rangle} = O(1)\), and therefore
	\[ I(\theta_1,\theta_2)^{1/2} \lesssim \EE_{\tilde{X}} \exp\left(- c' \norm{ v}^2\right)^{4/9} \]
	Note that
	\begin{align*}
		\iint_{R_3} e^{-c'\abs{\theta_1 \theta_2}^{1/11}} \, d\theta_1 d\theta_2 = O(1)
	\end{align*}
	and therefore
	\begin{equation*}
		\iint_{R_3} \sqrt{I(\theta_1,\theta_2)} \, d\theta \lesssim 1 + \iint_{R_3} \mathbb{P}_{\tilde{X}} \left( \norm{v} \leq \abs{\theta_1\theta_2}^{1/22}\right)^{4/9} d \theta
	\end{equation*}
	We show the calculation in the positive quadrant.  In each other quadrant replace the coordinates by their absolute values and retain their signs in the two coefficients.  
	Lemmas \ref{lem:small ball hard} and \ref{lem:small ball soft} still give the same bounds. Summing these four bounds only changes the bound by a constant. 
	Let us rewrite this by dividing everything inside of \(\mathbb{P}_{\tilde{X}} \left( \norm{v} \leq \abs{\theta_1\theta_2}^{1/22}\right)\) by \(\sqrt{\theta_1 \theta_2}\), which allows us to get coefficients whose product is 1:
	\begin{align*}
		\iint_{R_3} \mathbb{P}_{\tilde{X}} & \left( \norm{v} \leq (\theta_1\theta_2)^{1/22}\right)^{4/9} d \theta =                                                                                                                                                                                                                                   \\
		                                   & \iint_{R_3} \mathbb{P}_{\tilde{X}} \left(\norm{\left(\frac{\theta_1 }{\sqrt{\theta_1 \theta_2}}\abs{\lambda_j - \lambda}(A-\lambda)^{-1} + \frac{\theta_2}{\sqrt{\theta_1 \theta_2}} \abs{\lambda_k+\lambda}(A+\lambda)^{-1} \right) \tilde{X}} \leq (\theta_1\theta_2 )^{-5/11} \right) ^{4/9} d\theta.
	\end{align*}
	Now let us change coordinates:
	\begin{align*}
		\theta_1 & = \theta_1                 \\
		s        & = \sqrt{\theta_1 \theta_2}
	\end{align*}
	Note that \(s^2 = \theta_1 \theta_2\) and so \(\theta_2 = s^2/\theta_1\), which also implies that \(\theta_2/s = s/\theta_1\). We use this to compute the Jacobian:
	\[
		J = \frac{2s}{\theta_1}.
	\]
	Let us note that for \((\theta_1,\theta_2) \in R_3\) we may always say that \(\theta_1 \leq \theta_1 \theta_2 =s^2\) due to the fact that \(\theta_2 \geq 1\), and also that \(1 \leq s \leq 1/\delta\) (to see this note that the maximum that \(\sqrt{xy}\) can be on the disc \(x^2 +y^2 \leq r^2\) is \(r/\sqrt{2}\)  and we have \(r= \sqrt{2}/{\delta}\)). Therefore, we know that \(R_3\) is mapped inside the set
	\[
		\set{(\theta_1,s) \colon 1 \leq s \leq 1/\delta, 1 \leq \theta_1 \leq s^2}
	\]
	under the assignment \((\theta_1,\theta_2) \mapsto (\theta_1,s)\), so we take this as our new region of integration:
	\begin{align*}
		\iint_{R_3} \mathbb{P}_{\tilde{X}} & \left(\norm{\left(\frac{\theta_1 }{\sqrt{\theta_1 \theta_2}}\abs{\lambda_j - \lambda}(A-\lambda)^{-1} + \frac{\theta_2}{\sqrt{\theta_1 \theta_2}} \abs{\lambda_k+\lambda}(A+\lambda)^{-1} \right) \tilde{X}} \leq (\theta_1\theta_2 )^{-5/11} \right) ^{4/9} d\theta                                  \\
		\hfill                                                                                                                                                                                                                                                                                                                                     \\
		                                   & \lesssim \int_1^{\frac{1}{\delta}} \int_1^{s^2} \frac{s}{\theta_1} \mathbb{P}_{\tilde{X}} \left(\norm{\left(\frac{\theta_1 }{s}\abs{\lambda_j - \lambda}(A-\lambda)^{-1} + \frac{s}{\theta_1} \abs{\lambda_k+\lambda}(A+\lambda)^{-1} \right) \tilde{X}} \leq s^{-10/11} \right) ^{4/9} d \theta_1 ds
	\end{align*}

	Now let us do one final transformation to rewrite in terms of \(s^{-10/11}\) in order to apply Lemmas \ref{lem:small ball hard} and \ref{lem:small ball soft}.
	We let \(t = s^{-10/11}\) so that \(s = t^{-11/10}\) and therefore \(\abs{J} = \frac{11}{10} t^{-21/10} \). Our integral becomes
	\begin{align*}
		\hspace{-2em} & \lesssim \int^{1}_{\delta^{10/11}} t^{-16/5}  \int^{t^{-11/5}}_1 \theta_1^{-1} \mathbb{P}_{\tilde{X}} \left(\norm{\left(\theta_1 t^{11/10}\abs{\lambda_j - \lambda}(A-\lambda)^{-1} + \frac{1}{t^{11/10}\theta_1} \abs{\lambda_k+\lambda}(A+\lambda)^{-1} \right) \tilde{X}} \leq t \right) ^{4/9} d \theta_1 dt.
	\end{align*}
	Now, let us decompose the domain of integration into 2 regions, \(\Sigma_1\) and \(\Sigma_2\), with \(\Sigma_1\) being the set where \(\abs{\theta_1 t^{11/10} (\lambda_j-\lambda)} \geq \abs{\theta_1^{-1} t^{-11/10} (\lambda_k+\lambda)} \), and \(\Sigma_2\) being its complement. On \(\Sigma_1\) we decompose
	\[
		[\delta^{10/11},1] \subset \left[ \delta , \frac{2\sqrt{\abs{\lambda_j-\lambda}\abs{\lambda_k+\lambda}}}{3\abs{\lambda_L - \lambda}} \right] \cup \left[\frac{2\sqrt{\abs{\lambda_j-\lambda}\abs{\lambda_k+\lambda}}}{3\abs{\lambda_L - \lambda}} , 1\right]
	\]
	where \(\lambda_L\) is the eigenvalue in \( \left[\frac{\lambda}{2}, \frac{3\lambda}{2}\right]\) minimizing \(\abs{\lambda_L - \lambda}^{-1}\). Similarly, on \(\Sigma_2\) we decompose
	\[
		[\delta^{10/11},1] \subset \left[ \delta , \frac{2\sqrt{\abs{\lambda_j-\lambda}\abs{\lambda_k+\lambda}}}{3\abs{\lambda_L' + \lambda}} \right] \cup \left[\frac{2\sqrt{\abs{\lambda_j-\lambda}\abs{\lambda_k+\lambda}}}{3\abs{\lambda_L' + \lambda}} , 1\right]
	\]
	where \(\lambda_L'\) is the eigenvalue in \( \left[-\frac{3\lambda}{2}, - \frac{\lambda}{2} \right]\) minimizing \(\abs{\lambda_L' + \lambda}^{-1}\). \\

	Finally, we are in the position to apply Lemmas \ref{lem:small ball hard} and \ref{lem:small ball soft}. Let us show the integral on \(\Sigma_1\), the \(\Sigma_2\) case is equivalent. For ease of notation, let \(T_0 = \frac{2\sqrt{\abs{\lambda_j-\lambda}\abs{\lambda_k+\lambda}}}{3\abs{\lambda_L - \lambda}}\).  Intersect each integration interval below with $[\delta, 1]$, omitting empty intervals. Let us begin with the interval \([\delta,T_0] \cap [\delta, 1]\). In this interval we may apply \eqref{eq:soft constraint small ball prob}, yielding (by slightly changing $c_{\ref{lem:small ball soft}}$)
	\begin{align*}
		 & \int_{\delta}^{T_0} t^{-16/5} \int^{t^{-11/5}}_1 \theta_1^{-1} (t e^{-c_{\ref{lem:small ball soft}} \lambda \sqrt{n}})^{4/9} d \theta_1 dt \\
		 & \lesssim \delta^{-16/9} e^{-c_{\ref{lem:small ball soft}} \lambda \sqrt{n}}.
	\end{align*}
	If \(e^{-9c_{\ref{lem:small ball soft}} \lambda \sqrt{n}/16} \lesssim \delta\) then this term is \(O(1)\).
	Now, on the interval \([T_0,1]\) we apply \eqref{eq:hard small ball prob} to obtain
	\begin{align*}
		\int_{T_0}^1 t^{-16/5} \int^{t^{-11/5}}_1 \theta_1^{-1} (t)^{4/9} d \theta_1 dt & \lesssim \int^1_{T_0} t^{-124/45} \log(1/t) \, dt                                                                            \\
		                                                                                & \lesssim \int^1_{T_0} t^{-25/9} \, dt                                                                                      \\
		                                                                                & \lesssim T_0^{-16/9}                                                                                                       \\
		                                                                                & \lesssim \left(\frac{\abs{\lambda_L - \lambda}}{\sqrt{\abs{\lambda_j-\lambda}\abs{\lambda_k+\lambda}}}\right)^{16/9}       \\
		                                                                                & \lesssim n^{8/9} \left( \frac{\abs{\lambda_L - \lambda}^2}{n\abs{\lambda_j-\lambda}\abs{\lambda_k+\lambda}} \right)^{8/9}.
	\end{align*}
	The same bound clearly holds for the analogous term with numerator \(\abs{\lambda_{L'}+\lambda}\) from \(\Sigma_2\).

	Finally, we compute the integral over \(R_2\). For bounding this integral we only utilize \eqref{eq:hard small ball prob}, yielding our factor of \(\delta^{4/3}\) as follows. \\
	We only show the case when \(\abs{\theta_1} \geq 1\) and \(\abs{\theta_2} \leq 1\): the other case is identical upon interchanging the roles of \(\theta_1\) and \(\theta_2\). Noting that \(\iint_{R_2} e^{-c|\theta_1|^{1/5}} \, d\theta =O(1)\), the same decoupling from H\"{o}lder's inequality as with \(R_3\) yields
	\begin{align*}
		\iint_{R_2} \sqrt{I(\theta_1,\theta_2)} \, d\theta & \lesssim 1 + \iint_{R_2} \mathbb{P}_{\tilde{X}} \left( \norm{v} \leq \abs{\theta_1}^{1/5}\right)^{4/9} d \theta                          \\
		                                                   & \lesssim \int_1^{2/\delta} \int_{-1}^{1} \mathbb{P}_{\tilde{X}} \left( \norm{v} \leq \theta_1^{1/5}\right)^{4/9} d \theta_2\, d\theta_1,
	\end{align*}
	where in the second line we used the symmetry of our region and expression under exchanging \((\theta_1,\theta_2)\mapsto(-\theta_1,-\theta_2)\), and slightly enlarged our region of integration to the rectangle \([-1,1] \times [1,2/\delta]\).
	Dividing both sides of the inequality by \(\theta_1\) gives
	\begin{equation*}
		\int_1^{2/\delta} \int_{-1}^{1} \mathbb{P}_{\tilde{X}} \left(\norm{\left(\abs{\lambda_j - \lambda}(A-\lambda)^{-1} + \frac{\theta_2}{\theta_1} \abs{\lambda_k+\lambda}(A+\lambda)^{-1} \right) \tilde{X}} \leq \theta_1^{-4/5} \right) ^{4/9} d\theta _2\, d \theta_1.
	\end{equation*}
	Applying the transformation \(s = \theta_1^{-4/5}\), which gives \(d \theta_1 = -\frac{5}{4} s^{-9/4}\, ds\) gives
	\begin{equation*}
		\lesssim	\int_{(\delta/2)^{4/5}}^1 \int_{-1}^{1} s^{-9/4} \mathbb{P}_{\tilde{X}} \left(\norm{\left(\abs{\lambda_j - \lambda}(A-\lambda)^{-1} + \theta_2 s^{5/4} \abs{\lambda_k+\lambda}(A+\lambda)^{-1} \right) \tilde{X}} \leq s \right) ^{4/9} \, d\theta_2 \, ds.
	\end{equation*}
	Now we may apply Lemma \ref{lem:small ball hard} with \(s_1=1\) and \(s_2 = \theta_2 s^{5/4}\), yielding
	\begin{align*}
		\lesssim & \int_{(\delta/2)^{4/5}}^1 \int_{-1}^{1} s^{-9/4} s^{4/9} \, d\theta_2 \, ds \\
		\lesssim & \int_{(\delta/2)^{4/5}}^1 s^{-65/36} \, ds                                  \\
		\lesssim & (\delta^{4/5})^{-29/36}                                                  \\
		\lesssim & \delta^{-2/3},
	\end{align*}
	Therefore we have shown that on intersecting with the event \(\mathcal{E}_{\lambda}\),
	\begin{align}
		 & \int_{\norm{(\theta_1,\theta_2)}\leq \sqrt{2}/\delta} \sqrt{I(\theta_1,\theta_2)} \, d\theta \lesssim \delta^{-2/3} + \delta^{-16/9} e^{-c_{\ref{lem:small ball soft}} \lambda \sqrt{n}} + n^{8/9} \left( \frac{\abs{\lambda_L - \lambda}^2}{n\abs{\lambda_j-\lambda}\abs{\lambda_k+\lambda}} \right)^{8/9}
	\end{align}

	Now we can use this to finish the proof.
	\begin{align*}
		\EE_A^{\mathcal{E}_{\lambda}} & \sup_{r_1,r_2} \mathbb{P}_X^{\mathcal{E}_{\lambda}} \left( \frac{\abs{\langle (A-\lambda)^{-1}X,X \rangle -r_1}}{\norm{(A-\lambda)^{-1}}_{HS}} \leq \delta, \frac{\abs{\langle (A+\lambda)^{-1}X,X \rangle -r_2}}{\norm{(A+\lambda)^{-1}}_{HS}} \leq \delta, \frac{1}{\abs{\lambda_j-\lambda}\abs{\lambda_k+\lambda}n} \leq \varepsilon^{-2p}\right)                        \\
		\hfill                                                                                                                                                                                                                                                                                                                                                                                                      \\
		                              & \lesssim \EE_A^{\mathcal{E}_{\lambda}} \left[ \delta^2 \int_{\norm{(\theta_1,\theta_2)}\leq \sqrt{2}/\delta} \sqrt{I(\theta_1,\theta_2)} \, d\theta \ \mathds{1} \left\{\frac{1}{\abs{\lambda_j-\lambda}\abs{\lambda_k+\lambda}n} \leq \varepsilon^{-2p}\right\} \right]                                                                                                    \\
		                              & \lesssim \EE_A^{\mathcal{E}_{\lambda}} \left[\delta^{4/3} + \delta^{2/9} e^{-c_{\ref{lem:small ball soft}}\lambda \sqrt{n}} + \delta^2 n^{8/9} \left( \frac{\abs{\lambda_L - \lambda}^2}{n\abs{\lambda_j-\lambda}\abs{\lambda_k+\lambda}} \right)^{8/9} \mathds{1} \left\{\frac{1}{\abs{\lambda_j-\lambda}\abs{\lambda_k+\lambda}n} \leq \varepsilon^{-2p}\right\} \right]  \\
		                              & \lesssim \delta^{4/3} + \delta^{2/9} e^{-c_{\ref{lem:small ball soft}}\lambda \sqrt{n}} + \delta^2 n^{8/9} \EE_A^{\mathcal{E}_{\lambda}} \left[ \left( \frac{\abs{\lambda_L - \lambda}^2}{n\abs{\lambda_j-\lambda}\abs{\lambda_k+\lambda}} \right)^{8/9} \mathds{1} \left\{\frac{1}{\abs{\lambda_j-\lambda}\abs{\lambda_k+\lambda}n} \leq \varepsilon^{-2p}\right\} \right]
	\end{align*}
	Now let us apply H\"{o}lder's inequality to this with \(80/81+1/81=1\), using the deterministic bound $\lambda_L - \lambda| \leq \lambda/2 \leq (3/2) \sqrt{n}$, which controls the higher moments in the following application of H\"older's inequality.
	In the lines below, all random variables inside of expectations are still multiplied by \(\mathds{1} \left[ ( \abs{\lambda_j-\lambda} \abs{\lambda_k+\lambda}n)^{-1} \leq \varepsilon^{-2p}\right]\), which we omitted for ease of presentation.
	\begin{align*}
		 & \lesssim  \delta^{4/3} + \delta^{2/9} e^{-c_{\ref{lem:small ball soft}}\lambda \sqrt{n}} + \delta^2 n^{8/9}  \EE_A^{\mathcal{E}_{\lambda}} \left[ \left( \frac{1}{n\abs{\lambda_j-\lambda}\abs{\lambda_k+\lambda}} \right)^{(8/9)(81/80)} \right]^{80/81}  \EE_A^{\mathcal{E}_{\lambda}} \left[ \left(
		\abs{\lambda_L - \lambda}^2 \right)^{(8/9)(81)}\right]^{1/81}                                                                                                                                                                                                                                                                                                    \\
		 & \lesssim  \delta^{4/3} + \delta^{2/9} e^{-c_{\ref{lem:small ball soft}}\lambda \sqrt{n}} + \delta^2 n^{16/9} \EE_A^{\mathcal{E}_{\lambda}} \left[ \left( \frac{1}{n\abs{\lambda_j-\lambda}\abs{\lambda_k+\lambda}} \right)^{9/10} \mathds{1} \left\{\frac{1}{\abs{\lambda_j-\lambda}\abs{\lambda_k+\lambda}n} \leq \varepsilon^{-2p}\right\}\right]^{80/81}   \\
		 & \lesssim  \delta^{4/3} + \delta^{2/9} e^{-c_{\ref{lem:small ball soft}}\lambda \sqrt{n}} + \delta^2 n^{16/9}  \EE_A^{\mathcal{E}_{\lambda}} \left[ \left( \frac{1}{n\abs{\lambda_j-\lambda}\abs{\lambda_k+\lambda}} \right)^{9/10} \mathds{1} \left\{\frac{1}{\abs{\lambda_j-\lambda}\abs{\lambda_k+\lambda}n} \leq \varepsilon^{-2p}\right\} \right]^{80/81}
	\end{align*}
	Note that the same argument holds for the term coming from \(\Sigma_2\) which will have \(\EE_A \abs{\lambda_L' + \lambda}^2\), giving us a valid bound on the expectation which no longer makes reference to the eigenvalues \(\lambda_L, \lambda_{L'}\).  The contribution of $A \notin \mathcal{E}_\lambda$ is at most $\P(\mathcal{E}_\lambda^c)$.  
\end{proof}

\subsection{Bootstrapping}\label{subsec:bootstrapping}
Firstly, we state the Hanson-Wright inequality (\cite{hansonwright1}, \cite{hansonwright2}), used to replace the 2-norm with the Hilbert-Schmidt norm.
\begin{lemma} \label{lem:hansonwright}
	Let \(B>0\), \(\zeta \in \Gamma_B\) and \(X \sim \text{Col}_n(\zeta)\) and \(M \neq 0\) any \(m \times n\) matrix. Then for \(t \geq 0\)
	\begin{equation}
		\mathbb{P}_{X} \left(\abs{\norm{MX}_2 - \norm{M}_{\text{HS}}} > t \right) \leq 2 \exp \left(- \frac{ct^2}{B^4 \norm{M}^2}\right). \label{eq:Hanson-Wright}
	\end{equation}
\end{lemma}

First, we prove our base case:

\begin{lemma} \label{thm:boostrapping base case}
	For $ 0 < \varepsilon \leq 1$ and $\lambda$ in the prescribed range,
	\begin{equation*}
		\mathbb{P}(\sigma_{min}(A-\lambda) < \varepsilon n^{-1/2} \wedge \sigma_{min}(A+\lambda) < \varepsilon n^{-1/2}) \lesssim n^{18}\varepsilon + e^{-cn}.
	\end{equation*}
\end{lemma}
\begin{proof}
This event is contained in either single-location event.  Lemma \ref{lem:lsv edge} gives the stronger bound $C n^9 \varepsilon + C e^{-c n}$.  
\end{proof}

To complete the bootstrapping, we make use of the following lemma.
\begin{lemma} \label{thm:lin alg lemma}
	Let $U, V \geq 0$, $D \geq 18$, $1/2 \leq \tau \leq 2/3$ and $r \geq0$.  Suppose that for $0 < t \leq 1$,
	\[
	\P(U \leq t, V \leq t) \lesssim n^D t^{2 \tau} + r, \quad \P(U \leq t) + \P(V \leq t) \lesssim n^{D/2} t + r.
	\]
	Then, for $0 < \varepsilon \leq 1$,
	\[
	\P(UV \leq \varepsilon^2) \lesssim n^D \varepsilon^{4 \tau/(1  + 2 \tau)} + r.
	\]
\end{lemma}
\begin{proof}
	For any $t > 0$,
	\[
	\{UV \leq \varepsilon^2\} \subset \{U \leq \varepsilon^2/t\} \cup \{V \leq \varepsilon^2/t\} \cup \{U \leq t, V \leq t\}.
	\]
	Take $ t = \varepsilon^{2/(1 + 2 \tau)}$.  Both $t$ and $\varepsilon^2/t$ lie in $(0,1]$ and the resulting powers of $\varepsilon$ are $4 \tau/(1+ 2 \tau)$.  
\end{proof}

\begin{remark}
	We apply the lemma to $U = \sqrt{n} \sigma_{min}(A - \lambda)$ and $V = \sqrt{n} \sigma_{min} (A + \lambda)$.  The marginal hypotheses follow from Lemma \ref{lem:lsv edge} when $D \geq 18$.  
\end{remark}

\begin{lemma} \label{thm:bootstrap induction}
	Suppose that $D \geq 18$, $1/2 \leq \tau \leq 2/3$ and uniformly for all the shifts under consideration and every $0< t \leq 1$, 

	\begin{equation*}
		\mathbb{P}(\sigma_{min}(A-\lambda) \leq t n^{-1/2} \wedge \sigma_{min}(A+\lambda) \leq t n^{-1/2}) \lesssim n^{D}t^{2\tau} + C e^{-c \sqrt{\lambda \sqrt{n}}}.
	\end{equation*}
	Then the corresponding estimate in dimension $n+1$ holds with 
	\[
	D' = D + 25/9, \quad 2 \tau' = \min\left\{\frac{4}{3}, \frac{1}{5} + \frac{4 \tau}{1 + 2 \tau}\right\},
	\]
	with possibly smaller positive constants in the exponents.
\end{lemma}
\begin{proof}
	Set $L = \sqrt{\lambda \sqrt{n}}$, $r = Ce^{-c L}$, $U = \sqrt{n} \sigma_{min}(A - \lambda)$, $V = \sqrt{n} \sigma_{min} (A + \lambda)$ and $W = (UV)^{-1}$.  Also let $q = 2 \tau/ (1 + 2 \tau)$ and $p = 81/80$.  Lemma \ref{thm:lin alg lemma} gives
	$\P(W> x) \lesssim n^D x^{-q} + r$ for $x \geq 1$.  Thus,
	\begin{align*}
	\E[W^{9/10} \mathds{1}_{W \leq \varepsilon^{-2 p}} ] &\leq 1 + \frac{9}{10} \int_1^{\varepsilon^{-2p}} x^{-1/10} \P(W > x) \, dx \\
	&\lesssim n^D \varepsilon^{2 p q - 9p/5} + r \varepsilon^{-9p/5}.
	\end{align*}
	Here $q \leq 4/7  < 9/10$.  
	
	Initially, take $e^{-a L} \leq \varepsilon c_B n^{-1/2}$ with $a > 0$ sufficiently small.  We now invoke Proposition \ref{prop: reduction to distance problem}, the preceding norm bound and Theorem \ref{thm:bootstrapping}.  The joint probability in dimension $n+1$ with threshold $\varepsilon n^{-1/2}$ is bounded by
	\[
	C n^9 \varepsilon^2 + C n^{2/3} \varepsilon^{4/3} + C n^{25/9 + (80/81) D} \varepsilon^{2 - 16p/9 + (160p/81)q} + C n^{25/9} r^{80/81} \varepsilon^{2 - 16p/9} + C e^{-c 'L}.
	\]
	For the fixed $p$, the two new powers are $1/5 + 2q$ and $1/5$.  Since $L \geq \log^2 n$, the fourth term is absorbed into $C e^{-c"L}$.  The polynomial terms are bounded by $Cn^{D + 25/9} \varepsilon^{2 \tau'}$.  
	
	Above the initial range, the polynomial term exceeds one after adjusting its constant.  Below $\varepsilon_0 = e^{-a L}$, monotonicity implies that we can bound the probability by the value at $\varepsilon_0$.  The polynomial term at that point is exponentially small in $L$, since $L \gtrsim \log^2 n$.  
\end{proof}
Now we implement the bootstrapping.  
\begin{lemma} For every \( \varepsilon > 0 \) and \(\log^4(n)/\sqrt{n} \leq \lambda < \frac{5}{2} \sqrt{n}\)
	\begin{equation}
		\mathbb{P}(\sigma_{min}(A-\lambda) \leq \varepsilon n^{-1/2} \wedge \sigma_{min}(A+\lambda) \leq \varepsilon n^{-1/2}) \lesssim n^{31}  \varepsilon^{4/3}  + e^{-c\sqrt{\lambda n^{1/2}}}. \label{eq:fixed lambda estimate}
	\end{equation}
	\begin{proof} 
		We start with Lemma \ref{thm:boostrapping base case} so $2 \tau = 1$ and $D = 18$, and apply Lemma \ref{thm:bootstrap induction} four times.  The successive powers of $\varepsilon$ are
		\[
		1, \frac{6}{5}, \frac{71}{55}, \frac{418}{315}, \frac{4}{3}.
		\]
		The polynomial exponent is at most $18 + 4(25/9) < 31$.  Apply the estimates successively to the four principal-minor dimensions.  Their shift ranges are included in the prescribed region.  This proves the claim.

	\end{proof}
\end{lemma}
\subsection{Finishing argument with a union bound}\label{subsec:bulkedgeUB}
\begin{theorem} There exists \(c'>0\) such that
	\begin{equation}
		\mathbb{P} \left(
		\text{There exists } \lambda \in \left [\frac{\log^4(n)}{\sqrt{n}}, \frac{5}{2} \sqrt{n} \right]  \colon \text{both } \lambda \text{ and } -\lambda \text{ are eigenvalues of } A
		\right)
		= O(n^{-c'\log(n)})
	\end{equation}
	where \(c'\) and the implied constant only depend on \(B\).
\end{theorem}
\begin{proof}
	Consider a fixed value of \(\lambda\) and \(\varepsilon = n^{- c' \log(n)}\) for some \(c'>0\). Then \eqref{eq:fixed lambda estimate} gives that
	\begin{align*}
		\mathbb{P} & (\sigma_{min}(A-\lambda) \leq \varepsilon n^{-1/2} \wedge \sigma_{min}(A+\lambda) \leq \varepsilon n^{-1/2}) \lesssim \frac{C n}{\varepsilon} (n^{31} \varepsilon^{4/3} + e^{-c \log^2 n} \\
		&\lesssim n^{32} e^{-(a/3) \log^2 n} + n e^{-(c-a) \log^2 n} \\ 
		           &\lesssim n^{-c' \log n}
	\end{align*}
	if \(c'\) is chosen sufficiently small compared to \(c\) appearing in Lemma \ref{lem:no large gap}. \\

	Now let us union bound over possible values of \(\lambda\). For \(k \in \mathbb{Z}\), consider  \(\lambda = k \varepsilon n^{-1/2}\) such that \( \lambda \in [\log^4(n)/\sqrt{n}, 5\sqrt{n}/2 ]\). There are at most \(O(n \varepsilon^{-1})  \) such \(\lambda\).

	Suppose \(A\) has an eigenvalue \(\lambda_i\) such that both \(\lambda_i\) and \(-\lambda_i\) are eigenvalues of \(A\). Then \(\lambda_i \in \left[ (k - 1/2)\varepsilon n^{-1/2},  (k + 1/2)\varepsilon n^{-1/2}\right]\) for some \(k\). However, in this case we have that \(\sigma_{min}(A-\lambda) < \varepsilon n^{-1/2} \) and \(\sigma_{min}(A+\lambda) < \varepsilon n^{-1/2} \) for the corresponding \(\lambda = k \varepsilon n^{-1/2}\). Therefore, by the union bound
	\begin{align*}
		\mathbb{P} &\left(
		\text{There exists } \lambda \in \left [\frac{\log^4(n)}{\sqrt{n}}, \frac{5}{2} \sqrt{n} \right]  \colon \text{both } \lambda \text{ and } -\lambda \text{ are eigenvalues of } A
		\right) \\
		 & \qquad\qquad\lesssim \frac{n}{\eps} \left( n^{31} \eps^{4/3} + e^{-c \log^2 n} \right) \\
		 & \qquad\qquad\lesssim n^{32} e^{-(c'/3) \log^2 n} + n e^{-(c-c') \log^2 n}         \\
		 & \qquad\qquad\lesssim e^{-c'' \log^2 n}
	\end{align*}
	for some sufficiently small constant \(c''>0\).
\end{proof}

\section{Argument for \(\lambda < \log^4(n)/\sqrt{n}\)}\label{sec:near0}

Let \(G\) be an \(n \times n\) real symmetric matrix drawn from the GOE.
In particular, the entries on and above the diagonal are independent normal random variables, all having mean zero, and the \((i,j)\)-entry of \(G\) has variance \(1 + \delta_{ij}\), where \(\delta_{ij}\) is the Kronecker delta function.

For any random \(n \times n\) real symmetric matrix \(M\), we define the \(k\)-point correlation \(\rho^{(k)}_M\) as
\[ \int_{\mathbb{R}^k} f(x_1, \ldots, x_k) \rho_M^{(k)}(x_1, \ldots, x_k) \ d x_1 \cdots dx_k = k! \sum_{i_1 < \cdots < i_k} \E f(\lambda_{i_1}(M), \ldots, \lambda_{i_k}(M)), \]
where \(\lambda_1(M) \leq \cdots \leq \lambda_n(M)\) are the eigenvalues of \(M\) (counted with multiplicity) and \(f:\mathbb{R}^k \to \mathbb{R}\) is any continuous, symmetric, compactly supported function.
Here, $\rho_M^{(k)}(x_1, \ldots, x_k) \ d x_1 \cdots dx_k$ is interpreted as a distribution. 

We make the following definition for convenience.

\begin{definition}
	For \(K > 0\), we say a function \(f: \mathbb{R}^2 \to [0, 1]\) is a \emph{\(K\)-approximate anti-diagonal indicator function} if \(f\) is smooth, symmetric, compactly supported on \([-K, K] \times [-K, K]\), and such that
	\[ f(x, y) = 1 \implies x + y = 0. \]
\end{definition}

We let \(\|\cdot \|_\infty\) denote the \(L^\infty\)-norm.
We will need the following universality result, which does not appear in the literature.  However, the proof is a careful, but routine modification of the argument in \cite{MR3914908}, and is included in Appendix \ref{sec:universalityproof}.

\begin{theorem}[Universality] \label{thm:universality}
	Let \(A\) be an \(n \times n\) random matrix with atom variable \(\xi\). There exists \(\varepsilon>0\) depending only on \(\xi\) such that for any smooth \(f_n\)
	supported on
	\([-n^\eps, n^\eps]^2\) satisfying \(\||\nabla f_n|\|_\infty\leq n^\eps\) the following holds:
	\begin{equation} \label{eq:universality}
		\left| \int_{\mathbb{R}^2 } f_n(x, y) \rho_{\sqrt{n}A}^{(2)}(x, y) \ dxdy - \int_{\mathbb{R}^2}f_n(x, y) \rho^{(2)}_{\sqrt{n}G}(x, y) \ dxdy \right| \longrightarrow 0.
	\end{equation}
\end{theorem}

The main theorem of this section is that small singular values are also simple.

\begin{theorem}[Small singular values are simple] \label{thm:small-sing-values}
	Let \(\eps > 0\), and let \(A\) be any \(n \times n\) real symmetric random matrix.
	Assume for any \(n^\eps\)-approximate anti-diagonal indicator function \(f_n\) which satisfies \(\||\nabla f_n|\|_\infty\leq n^\eps\),
	\begin{equation} \label{eq:cmpgoe}
		\left| \int_{\mathbb{R}^2 } f_n(x, y) \rho_{\sqrt{n}A}^{(2)}(x, y) \ dxdy - \int_{\mathbb{R}^2}f_n(x, y) \rho^{(2)}_{\sqrt{n}G}(x, y) \ dxdy \right| \longrightarrow 0
	\end{equation}
	Then
	\begin{equation*}
		\Prob \left( \exists i \neq j : |\lambda_i(A)|, |\lambda_j(A)| \leq \frac{\log^4 n}{\sqrt{n}} \text{ and } \lambda_i(A) + \lambda_j(A) = 0 \right) \longrightarrow 0
	\end{equation*}
	as \(n \to \infty\).
\end{theorem}
The proof of this result is in the following section.

\section{Proof of Theorem \ref{thm:small-sing-values}}\label{section:proof-of-small-sing-values}

We recall some facts about the GOE and the sine kernel that we will need in the proof of Theorem \ref{thm:small-sing-values}; these can be found in \cite{MR2760897, MR2514781} as well as many other classical texts.

Define the Dyson sine kernel
\[ \ksine(x,y) = \frac{\sin(x-y)}{\pi(x-y)} \]
with the usual convention that \(\frac{\sin x}{x} = 1\) when \(x = 0\).
We also define the matrix-valued sine kernel for \(\beta = 1\),
\[ \kgoesine = \begin{bmatrix}
		\ksine(x, y)                                             & - \frac{\partial \ksine}{\partial y} (x, y) \\
		- \frac{1}{2}\sgn(x - y) + \int_{y}^x \ksine(t, y) \, dt & \ksine(x, y)
	\end{bmatrix}. \]
(Here, we use the conventions and basis from \cite{MR2760897}.)

Define the \(n\)-th Hermite polynomial by
\[ \herm_n(x) = (-1)^n e^{x^2/2} \frac{d^n}{dx^n} e^{-x^2/2}. \]
Note that \(\herm_n\) is a monic polynomial.
The \(n\)-th normalized oscillator wave-function is defined as
\[ \wf_n(x) = e^{-x^2/4} \frac{1}{\sqrt{\sqrt{2 \pi} n!}} \herm_n(x). \]
These functions satisfy the orthogonality relation
\[ \int_{\mathbb{R}} \wf_j(x) \wf_k(x) \, dx = \delta_{jk}. \]
For convenience, we define
\[ \phi_j(x) = n^{1/4} \wf_j \left( \frac{x}{\sqrt{n}} \right); \]
although $\phi_j$ depends on $n$, we do not denote this in our notation. 
Define the scaled GUE kernel
\[ \kgue(x,y) = \frac{1}{n} \sum_{i=0}^{n-1} \phi_i(x) \phi_i(y), \]
and the scaled GOE kernel
\begin{align*} \kgoe(x,y) & =
               \begin{bmatrix}
	               \kgue(x,y)                                        & - \frac{\partial \kgue}{\partial y}(x, y) \\
	               -\frac{1}{2}\sgn(x-y) + \int_y^x \kgue(t, y)\, dt & \kgue(x,y)
               \end{bmatrix}                                                                                                           \\
                          & \qquad + \frac{1}{2n} \begin{bmatrix}
	                                                  \phi_{n-1}(x) \oeps \phi_n(y)            & - \phi_{n-1}(x)\phi_n(y)      \\
	                                                  (\int_y^x \phi_{n-1}(t) \,dt)\oeps \phi_n(y) & \oeps \phi_n(x) \phi_{n-1}(y)
                                                  \end{bmatrix}                                                                                             \\
                          & \qquad + \begin{cases}
	                                     \begin{bmatrix}
			\frac{\phi_{n-1}(x)}{\ip{\phi_{n-1}}{1}}                 & 0                                        \\
			\frac{\int_{y}^x \phi_{n-1}(t)\, dt}{\ip{\phi_{n-1}}{1}} & \frac{\phi_{n-1}(y)}{\ip{\phi_{n-1}}{1}}
		\end{bmatrix}, & \text{ if \(n\) is odd},                              \\
	                                     0,                                                                                                                                                     & \text{ if \(n\) is even},
                                     \end{cases}
\end{align*}
where
\[ (\oeps f)(x) = \int_{\mathbb{R}} \frac{1}{2}\sgn(x-y)f(y)\,dy \]
for any integrable function \(f\).  Here,
\[ \ip{f}{g} = \int_{\mathbb{R}} f(x) g(x) \, dx.\]

Recall that the correlation functions \(\rho_{\sqrt{n}G}^{(k)}\) for the GOE can be expressed in a Pfaffian form involving the kernel \(\kgoe\).
Similarly, the limiting correlation functions \(\rho_{\mathrm{sine},1}^{(k)}\) of the GOE can be expressed in terms of \(\kgoesine\).  We refer the reader to \cite{MR2760897, MR2514781} for the exact definitions.

We will prove the following.

\begin{theorem}[Limiting kernel for the GOE] \label{thm:goe-kernel-limit}
	There exists \(\eps > 0\) so that
	\[ \sup_{|x| + |y| \leq n^\eps} \left| \kgoe(x,y) - \kgoesine(x,y) \right| = O(n^{-1/100}). \]
\end{theorem}
\begin{remark}
	The \(O(n^{-1/100})\) error is far from optimal but will suffice for our purposes.
\end{remark}

As a corollary of Theorem \ref{thm:goe-kernel-limit}, we obtain the following.

\begin{corollary}
	There exists \(\eps > 0\) so that for any integer \(k \geq 1\) and any continuous, compactly supported, symmetric function \(f_n: [-n^\eps, n^\eps]^k \to \mathbb{R}\),
	\begin{align*}
		\int_{\mathbb{R}^k} & f_n(x_1, \ldots, x_k) \rho^{(k)}_{\sqrt{n}G}(x_1, \ldots, x_k) \, dx_1 \cdots dx_k                                                                                         \\
		                    & = \int_{\mathbb{R}^k} f_n(x_1, \ldots, x_k) \rho^{(k)}_{\mathrm{sine},1}(x_1, \ldots, x_k) \, dx_1 \cdots dx_k  + O_k \left( n^{-1/100} \int_{\mathbb{R}^k} |f_n| \right).
	\end{align*}
	In particular, since \(\rho_{\mathrm{sine},1}^{(k)}\) is bounded (see, for instance, \cite{MR2760897}), we have
	\begin{equation} \label{eq:key-goe-correlation-bnd}
		\left| \int_{\mathbb{R}^k} f_n(x_1, \ldots, x_k) \rho^{(k)}_{\sqrt{n}G}(x_1, \ldots, x_k) \, dx_1 \cdots dx_k \right| \ll_k \int_{\mathbb{R}^k} |f_n|.
	\end{equation}
\end{corollary}

We can now prove Theorem \ref{thm:small-sing-values}.
\begin{proof}[Proof of Theorem \ref{thm:small-sing-values}]
	Let \(f_n\) be a \(2\log^4 n\)-approximate anti-diagonal indicator function so that \(f_n(x, y) = 1\) when
	\[ (x, y) \in \{ (x, y) : x + y = 0 \text{ and } |x|, |y| \leq \log^4 n\} \]
	and
	\(f_n(x, y) = 0\) whenever \(|x + y| \geq \log^{-5} n\).
	One can construct such a function so that \(\||\nabla f_n |\|_{\infty} = O(\log^5 n)\) and
	\begin{equation} \label{eq:supp-fn}
		m(\supp f_n) = o(1),
	\end{equation}
	where \(\supp f_n\) is the support of \(f_n\) and \(m\) is the Lebesgue measure on \(\mathbb{R}^2\).

	We have
	\begin{align*}
		\Prob  & \left( \exists i \neq j : |\lambda_i(A)|, |\lambda_j(A)| \leq \frac{\log^4 n}{\sqrt{n}} \text{ and } \lambda_i(A) + \lambda_j(A) = 0 \right) \\
		\qquad & \leq \Prob \left( \sum_{i < j} f_n(\sqrt{n}\lambda_i(A), \sqrt{n} \lambda_j(A)) \geq 1 \right)                                               \\
		\qquad & \leq \E \sum_{i < j} f_n(\sqrt{n}\lambda_i(A), \sqrt{n} \lambda_j(A))
	\end{align*}
	by Markov's inequality.
	Since
	\[ \E \sum_{i < j} f_n(\sqrt{n}\lambda_i(A), \sqrt{n} \lambda_j(A)) = \frac{1}{2} \int_{\mathbb{R}^2 } f_n(x, y) \rho_{\sqrt{n}A}^{(2)}(x, y) \ dxdy \]
	we can apply \eqref{eq:cmpgoe} and \eqref{eq:key-goe-correlation-bnd} to obtain
	\begin{align*}
		\Prob  & \left( \exists i \neq j : |\lambda_i(A)|, |\lambda_j(A)| \leq \frac{\log^4 n}{\sqrt{n}} \text{ and } \lambda_i(A) + \lambda_j(A) = 0 \right) \\
		\qquad & \ll \int_{\mathbb{R}^2}|f_n| + o(1)                                                                                                          \\
		\qquad & \leq m(\supp f_n) + o(1).
	\end{align*}
	In view of \eqref{eq:supp-fn}, the proof is complete.
\end{proof}

It remains to prove Theorem \ref{thm:goe-kernel-limit}

\begin{proof}[Proof of Theorem \ref{thm:goe-kernel-limit}]
	The proof follows the arguments of \cite{MR2760897} (or alternatively \cite{MR2514781}).
	Indeed, once one has the proper asymptotics for the oscillatory regime of \(\phi_n\) and \(\phi_n'\), one can apply the arguments from \cite[Section 3.9]{MR2760897} nearly verbatim.
	Since these are standard arguments, we omit the details.

	There are a number of ways to obtain the proper asymptotics for \(\phi_n\) and \(\phi_n'\).
	In fact, since we do not require sharp asymptotic bounds, the result can be obtained with minor modifications to standard Plancherel--Rotach asymptotic expansions.
	For instance, one can modify the proof given in \cite[Section 3.5]{MR2760897} (in particular, see \cite[Lemma 3.5.4]{MR2760897}).  Similar modifications can be made to the proofs in \cite{MR2514781}.
	Since the modifications are fairly standard, we omit the details.
	Alternatively, one can apply the results from the more recent work \cite{MR5056913} directly; we note that this newer work provides much better error estimates than we require.
	Lastly, since the Hermite functions are parabolic cylinder functions, one could instead use the classical asymptotic result for the parabolic cylinder functions \cite{MR109898}.
\end{proof}

\appendix

\section{Single-location Least Singular Value at the edge}\label{appendix:bulkLSV}
In this section, we prove a single-location bound that is independent of the two-location estimates.  

We first justify using the necessary results from \cite{camposlsv}.  On $\|A_n\| \leq 4 \sqrt{n}$ and $|\lambda| \leq 4 \sqrt{n}$, set $M = (A_n - \lambda)/2$.  Then $\|M\| \leq 4 \sqrt{n}$, its eigenvectors equal those of $A_n$ and the directions of $M^{-1}z$ equal those of $(A_n - \lambda)^{-1} z$.  The eigenvector LCD bound is \cite[Lemma 4.1]{camposlsv}.  For the inverse-direction condition, writing $v = (A_n - \lambda)^{-1} z/ \|(A_n - \lambda)^{-1} z\|$ gives
\[
A_n v = \lambda v + tw, \quad w = z/\|z\|, \quad 0 < t = \frac{\|z\|}{\|(A_n - \lambda)^{-1} z\|} \leq 8 \sqrt{n}.
\]  
Theorem 4.3 of \cite{camposlsv} permits $|t| \leq 4 \sqrt{n}$.  Its proof in Appendix III applies with only cosmetic changes for $8 \sqrt{n}$.  The shifted incompressibility estimate is their Lemma II.4.  Integrating the fixed-$w$ bounds over the independent vector and applying Markov's inequality verifies the single-resolvent event, denoted by $\mathcal{F}_\lambda$, with $\P(\mathcal{F}_\lambda^c) \leq C e^{-c n}$.  

To avoid assuming invertibility, we can simply add a small Gaussian perturbation to every entry which can be made small enough to not influence the result.

\begin{lemma}\label{lem:key edge lemma}
	For \(\abs{\lambda} \leq 4 \sqrt{n}\), let $\mu_k(\lambda)$ be the singular values of $(A_n- \lambda)^{-1}$ in decreasing order.  For $e^{-a_0 n} \leq \delta$, $\varepsilon \leq 1$,
	\begin{align*}
		\EE_A^{\mathcal{F}_\lambda}  \sup_{r}\mathbb{P}_X & \left( \frac{\abs{\langle (A-\lambda)^{-1}X,X \rangle -r}}{\norm{(A-\lambda)^{-1}}_{\text{HS}}} \leq \delta, \frac{\mu_1(\lambda)}{\sqrt{n}} \leq \frac{1}{\varepsilon} \right)                \\
		                                          & \lesssim \delta n^{7/6} \left[ \EE_A \left(\frac{\mu_1(\lambda)}{\sqrt{n}} \right)^{7/9} \mathds{1} \set{\frac{\mu_1(\lambda)}{\sqrt{n}} \leq \frac{1}{\varepsilon}} \right]^{6/7} + e^{-cn}.
	\end{align*}
\end{lemma}
\begin{proof}
	We apply \cite[Lemma 9.4]{camposlsv}.  Converting to the Hilbert-Schmidt scale replaces the threshold by $\delta \|(A_n - \lambda)^{-1}\|_{HS}/ \mu_1$.  If that threshold exceeds one, the estimate is trivial.  The resulting bound is the expectation of 
	\[
	C \delta  \frac{\|(A_n - \lambda)^{-1} \|_{HS}}{\mu_1} \sum_{k=2}^{\lfloor c n\rfloor} e^{-c k} \left( \frac{\mu_1}{\mu_k} \right)^{2/3}.  
	\]
	As in the original H\"older step, use exponents $14, 14, 7/6$ and 
	\[
	\frac{\|(A_n- \lambda)^{-1} \|_{HS}}{\mu_1} \leq \sqrt{n}, \quad \frac{\sqrt{n}}{\mu_k} \leq 8n.
	\]
	These give $n^{1/2} n^{2/3} = n^{7/6}$ times the stated moment.  The weighted sum is $O(1)$.  
\end{proof}

For use in the bootstrap, we also record the shifted distance reduction from \cite[Section 6]{camposlsv}.  
Set $Y= \mu_1(\lambda)/\sqrt{n}$.  Uniformly in the shifted range,
\begin{equation} \label{eq:distance}
\P(\sigma_{min}(A_{n+1} - \lambda) \leq \varepsilon n^{-1/2}) \lesssim \varepsilon +  e^{-c n} + \sup_r \P_{A_n, X} (|\langle A_n - \lambda)^{-1} X, X \rangle - r| \leq C \varepsilon \|(A_n - \lambda)^{-1} X \|, Y \leq \varepsilon^{-1}).  
\end{equation}
Now, we justify the cutoff.  No-gaps delocalization supplies a positive fraction of coordinates $|u_j|  \geq b/\sqrt{n}$ of a full-matrix eigenvector  nearest $\lambda$.  If its minor has $\sqrt{n} \sigma_{min}(A^{(j)} - \lambda) \leq \varepsilon$, the block eigenvector equation forces $|\langle v, X^{(j)}\rangle| \leq C \varepsilon$ for a nearest minor eigenvector $v$.  Conditioning on that minor, the eigenvector LCD estimate bounds this by $C \varepsilon + C e^{-c n}$.  Then, average the row indicators.  Otherwise, a positive fraction of usable rows have the complementary minor event and so $Y \leq \varepsilon^{-1}$.  The exact column-distance formula gives \eqref{eq:distance}.  The lower bound $\|X\| \geq b \sqrt{n}$ and the matrix norm bound allow replacement of $\sqrt{1 + \|(A_n - \lambda)^{-1} X\|^2}$ by a constant times its second term.  These events and the eigenvector conditions fail only with exponentially small probability (see \cite[Section 6]{camposlsv}).  Note that the scalar shift does not change the eigenvectors.  
	
From Lemma \ref{lem:hansonwright}, increasing a fixed constant gives
\[
\P_X (\|(A_n - \lambda)^{-1} X\| > C \sqrt{\log(e/\varepsilon)} \|(A_n - \lambda)^{-1}\|_{HS} ) \leq C \varepsilon^2.
\]
Combining with Lemma \ref{lem:key edge lemma} gives, initially for $e^{-an} \leq \varepsilon \leq n^{-1}$, 
\begin{equation}\label{eq:bootstrapsingle}
	\P(\sigma_{min}(A_{n+1} - \lambda) \leq \varepsilon n^{-1/2}) \lesssim \varepsilon + e^{-c n} + n^{7/6} \varepsilon \sqrt{\log(e/\varepsilon)} [\E(Y^{7/9} \mathds{1}_{Y \leq \varepsilon^{-1}})^{6/7}].
\end{equation}

\begin{lemma} \label{thm:base case}
	Uniformly for all shifts in the prescribed range, and every $\varepsilon > 0$, 
	\begin{equation} 
		\mathbb{P}(\sigma_{min}(A_{n} - \lambda) \leq \varepsilon n^{-1/2}) \lesssim n^{7/6} \varepsilon^{1/4} + C e^{-cn} \label{eq:base case}
	\end{equation}
\end{lemma}
\begin{proof}
	The truncated moment in \eqref{eq:bootstrapsingle} is at most $\varepsilon^{-7/9}$.  Thus, the last term is at most 
	\[
	C n^{7/6} \varepsilon^{1/3} \sqrt{\log(e/\varepsilon)} \leq C n^{7/6} \varepsilon^{1/4}.
	\]
	For $\varepsilon < e^{-a n}$, we use monotonicity at $e^{-a n}$ and decrease the constant in the exponent.  The change from $n$ to $n+1$ only changes the constants.  
\end{proof}

\begin{lemma}\label{thm:bootstrap lemma}
	Suppose $0 < \kappa \leq 1$, $\kappa \neq 7/9$ and uniformly in the shifts under consideration,
	\[
	\P(\sigma_{min}(A_n - \lambda) \leq t n^{-1/2}) \lesssim n^D t^\kappa + C e^{- b n}.
	\]
	Then the next dimension satisfies the same type of bound with 
	\[
	D' = D + 5/3, \quad \kappa ' = \min\{1, 1/3 + 6 \kappa /7\}
	\]
	with a possibly smaller constant in the exponent.
\end{lemma}

\begin{proof}
	Splitting at one, the truncated moment satisfies
	\begin{align*}
	\E(Y^{7/9} \mathds{1}_{Y \leq \varepsilon^{-1}} ) &\leq 1 + \frac{7}{9} \int_1^{\varepsilon^{-1}} t^{-2/9} \P(Y > t) \, dt \\
	&\lesssim n^D \max\{1, \varepsilon^{\kappa-7/9}\} + C e^{- b n} \varepsilon^{-7/9}.
	\end{align*}
	We insert this into \eqref{eq:bootstrapsingle}.  For $\varepsilon \geq e^{-a n}$, we use $\sqrt{\log(e/\varepsilon)} \leq C \sqrt{n}$ at this iteration.  The principal term is at most $C n^{D+5/3} \varepsilon^{\kappa'}$.  The exceptional contribution is bounded by $C n^{5/3} e^{-b n/7} \varepsilon^{1/3}$ so is exponentially small.  Monotonicity below $e^{-a n}$ and the trivial upper range gives the statement for all thresholds.

\end{proof}

	Starting with $D = 7/6$ and $\kappa = 1/4$, three applications give
\[
\frac{1}{4} \rightarrow \frac{23}{42} \rightarrow \frac{118}{147} \rightarrow \min\left\{ 1, \frac{1051}{1029}\right\} =1, \quad D \leq \frac{7}{6} + 3 \frac{5}{3} = \frac{37}{6} < 9.  
\]
No iterate equals $7/9$.  We state this result in the following lemma.

\begin{lemma}\label{lem:lsv edge}
	Let \(A_n \sim \text{Sym}_n(\zeta), \zeta \in \Gamma_B\), every deterministic \(\lambda \in \R\) and every $\varepsilon \geq 0$, 
	\begin{equation}
		\mathbb{P} \left( \sigma_{\text{min}}(A_n-\lambda) \leq \varepsilon n^{-1/2} \right) \lesssim n^{9} \varepsilon + e^{-cn}
	\end{equation}
	where \(c>0\) depends only on \(B\).
\end{lemma}
\begin{proof}
	The preceding iteration proves the stronger polynomial factor $n^{37/6}$ in the bounded shift range.  To apply it along the finitely many minor dimensions, it suffices to treat $|\lambda| \leq (7/2) \sqrt{n}$.  These shifts lie $[-4 \sqrt{m}, 4 \sqrt{m}$ for each of the  finitely many dimensions $m$ used.  Outside that range, use $\|A_n\| \leq (13/4) \sqrt{n}$ which fails with probability $C e ^{-c n}$ by \cite[(39)]{camposlsv}.  Small thresholds are then impossible, while the displayed polynomial bound is trivial for larger thresholds.  
\end{proof}

\section{Proof of Theorem \ref{thm:universality}}  \label{sec:universalityproof}

Throughout this appendix, we use $A$ to be the normalized Wigner matrices (whose entries have variance $1/n$).  

\subsection{Notation and Auxiliary Results}
Fix constants \(\tau, \sigma > 0\) such that
\begin{equation}\label{eq:tausigmarelation}
	3 \tau + 2 \sigma < 1
\end{equation}
and set
\[
	g_n = n^{-1+ \tau}, \mathfrak{G}_n = n^{-\tau}.
\]
For \(V = \diag(V_1, \dots, V_n)\), let
\[
	m_V(z) = \frac{1}{n} \Tr (V-z)^{-1}  = \frac{1}{n} \sum_{i=1}^n \frac{1}{V_i - z}.
\]
\begin{definition} [Regularity]
	We say that \(V\) is \(\tau\)-regular if there are constants \(c, C, C_V > 0\), independent of \(n\) such that
	\[
		c \leq \Im m_V(E + i\eta) \leq C
	\]
	whenever
	\[
		|E| \leq \mathfrak{G}_n \text{ and } g_n \leq \eta \leq 10
	\]
	and
	\[
		\|V\| \leq n^{C_V}.
	\]
	Note that this says that \(V\) is \((g_n, \mathfrak{G}_n)\)-regular as used in \cite[Definition 2.1]{MR3914908}.
\end{definition}

For \(0 < q < 1\), set
\[
	I_q = [-q \mathfrak{G}_n, q \mathfrak{G}_n] \text{ and } \mathcal{C}_q = \{i: V_i \in I_q\}.
\]
We consider times such that
\[
	g_n n^{\sigma} \leq t \leq n^{-\sigma} \mathfrak{G}_n^2
\]
or equivalently,
\[
	n^{-1 + \tau + \sigma} \leq t \leq n^{- \sigma - 2 \tau}.
\]
For \(t = n^{-1+ \omega}\), this translates to
\[
	\tau + \sigma \leq \omega \leq 1 - \sigma - 2 \tau.
\]
The condition \eqref{eq:tausigmarelation} guarantees that such \(\omega\) exist.

\begin{lemma}[Wigner matrices are regular]
	For our random matrix \(A\),
	\[
		V_A = \diag(\lambda_1(A), \dots, \lambda_n(A)).
	\]
	Then, \(V_A\) is \(\tau\)-regular with overwhelming probability.
\end{lemma}

\begin{proof}
	By the local semicircle law \cite{MR3068390}, for every fixed \(\delta, D > 0\), with probability at least \(1 - n^{-D}\),
	\[
		\sup_{|E| \leq n^{-\tau}, n^{-1+ \tau} \leq \eta\leq 10} |m_A(E + i\eta) - m_{sc}(E + i \eta) | \leq \frac{n^\delta}{n \eta}.
	\]
	Note that the assumptions on our random variables are sufficient to invoke this theorem.
	If we let \(\delta < \tau/2\), the right-hand side of the above equation is \(o(1)\) uniformly on the domain.  Furthermore, \(\Im m_{sc}(E + i \eta) = \Theta(1)\) on this domain and \(\|A\| \leq 3\) with overwhelming probability.
\end{proof}

Let \(W\) be an independent copy of the GOE and set
\[
	H_t = V + \sqrt{t} W
\]
Let \(x_i(t)\) be the eigenvalues of \(H_t\).
Due to the orthogonal invariance of \(W\), \(A + \sqrt{t} W\) has the same eigenvalue law as \(V_A + \sqrt{t} W\).  For the remainder of the proof, we let \(V\) be a deterministic \(\tau\)-regular diagonal matrix.  Thus, the deterministic statements about regularity in the remainder of the proof occur with overwhelming probability.  We use \(\gamma_i(t)\) to denote the classical locations for the free convolution density \(\rho_{fc,t}\).

\begin{proposition}[Rigidity] \label{prop:rigidity} \cite[Theorem 2.7]{MR3914908}
	Fix \(0 < q < 1\) and suppose
	\[
		n^{-1 + \tau + \sigma} \leq t \leq n^{-\sigma - 2 \tau}.
	\]
	For every \(\varepsilon > 0\) and \(D > 0\),
	\[
		\mathbb{P} \left(\sup_{i \in \mathcal{C}_q} |x_i(t) - \gamma_i(t) | \geq \frac{n^\varepsilon}{n}\right) \leq n^{-D}.
	\]
	Also,
	\[
		\mathbb{P} \left(\sup_{i} |x_i(t) - V_j | \geq 3 \sqrt{t}\right) \leq n^{-D}.
	\]
\end{proposition}

The following homogenization result is a crucial step in the proof.
\begin{proposition} \cite[Theorem 3.1]{MR3914908}\label{prop:homogenization}
	Let
	\[
		t_0 = n^{-1 + \omega_0}, \quad t_1 = n^{-1+ \omega_1}, \quad 0 < \omega_1 < \omega_0/2,
	\]
	and assume that
	\[
		\tau + \sigma \leq \omega_0 \leq 1 - \sigma - 2 \tau.
	\]
	Define
	\[
		t_2 = \max\{n^{-\omega_1/15} t_1, n^{-4(\omega_0/2 - \omega_1)/3} t_1\}
	\]
	and set
	\[
		0 < \varepsilon_b < \min\{(\omega_0/2 - \omega_1)/3, \omega_1/60\}.
	\]
	Suppose \(i_0 \in \mathcal{C}_q\), \(\gamma_{i_0}(t_0) = 0\) and \(\rho_{fc, t_0}(0) = \rho_{sc}(0)\).  Then, there is a coupling to a stationary GOE Dyson Brownian motion \(y_i(t)\) such that, with overwhelming probability, uniformly for \(|u| \leq t_2\) and \(|i| \leq n t_1 n^{\varepsilon_b}\),
	\begin{align*}
		(x_{i_0 +i}(t_0 + t_1 + u)) & - \gamma_{i_0}(t_0 + t_1 + u)) - y_{n/2 + i} (t_0 + t_1 +u)                                                                                                 \\
		                            & = \sum_{|j| \leq n^{\omega_1 + (\omega_0/2 - \omega_1)/3}} \zeta\left( \frac{i-j}{n}, t_1 \right) (x_{i_0 + j}(t_0) - y_{n/2 + j}(t_0)) + \mathcal{E}_{hom}
	\end{align*}
	where for every \(\varepsilon > 0\),
	\[
		|\mathcal{E}| \leq C \frac{n^{\varepsilon}}{n}\left( \frac{n^{\omega_1/3}}{n^{\omega_0/6}} + n^{-\omega_1/60}\right)
	\]
	and 
	\[
		\zeta(x,t) = \frac{1}{n} p_t(0, \frac{x}{\rho_{sc}(0)})
	\]
	where \(p_t(x,y)\) is the fundamental solution of
	\[
		\partial_t f(x) = \int \frac{f(y) - f(x)}{(x-y)^2} \rho_{fc,t}(y) \, dy.
	\]
\end{proposition}
The kernel \(\zeta(x,t)\) admits the following estimates.
\begin{lemma}\cite[Proposition 3.2]{MR3914908}\label{lem:kernelestimates}
	For \(0 \leq t \leq 1\) and \(x \in \mathbb{R}\),
	\[
		\int \zeta(x,t) \, dx = 1, \quad 0 \leq \zeta(x,t) \leq C \frac{t}{x^2 + t^2}
	\]
	and for \(k = 1, 2, 3\),
	\[
		|\partial_x^k \zeta(x,t)| \leq \frac{C}{t^k} \frac{t}{x^2 + t^2}.
	\]
\end{lemma}

\subsection{GOE kernel Corollary}
We record a simple consequence of Theorem \ref{thm:goe-kernel-limit}.

\begin{corollary} \label{cor:sinecomparison}
	There exists \(\varepsilon_G > 0\) such that for \(h_n: \mathbb{R}^2 \rightarrow \mathbb{C}\) a continuous, symmetric function supported on \([-n^{\varepsilon_G}, n^{\varepsilon_G}]^2\) then
	\[
		\left| \int_{\mathbb{R}^2} h_n(\mathbf{u}) \left( \rho_{\sqrt{n} G}^{(2)} - \rho_{sine, 1}^{(2)}(\mathbf{u}) \right) \, d \mathbf{u} \right| \leq  C n^{-1/100} \int_{\mathbb{R}^2} |h_n(\mathbf{u}| \, d \mathbf{u}.
	\]
	In particular,
	\[
		\left| \int h_n \rho^{(2)}_{\sqrt{n}G} \right| \leq C \int |h_n|.
	\]
\end{corollary}

\subsection{Some Reductions}
For an \(E \in \mathbb{R}\), we define
\[
	a_{E,t} := \frac{\rho_{fc,t}(E)}{\rho_{sc}(0)}
\]
and
\begin{equation} \label{eq:Bdef}
	B_{E,t} := \sqrt{n} a_{E,t} (H_t - E) = a_{E,t} ( \sqrt{n} V + \sqrt{nt}W - \sqrt{n} E).
\end{equation}
The eigenvalues of \(\sqrt{n} B\) are
\[
	n a_{E,t} (\lambda_i(H_t) - E),
\]
which have the same limiting density at the origin as the eigenvalues of \(\sqrt{n}G\).
In the remainder, we prove the following result on the universality of Gaussian divisible ensemble with a small Gaussian component.
\begin{proposition} \label{prop:smalltuniversality}
	Fix \(\sigma, \tau\) as before and let \(V\) be a deterministic \(\tau\)-regular diagonal matrix and let
	\[
		n^{-1  +\tau+\sigma} \leq t \leq n^{-\sigma - 2 \tau}, \quad |E| \leq q n^{-\tau}, \quad 0 < q< 1.
	\]
	Let \(B\) be defined as in \eqref{eq:Bdef} and let \(G\) be a GOE.  There exists \(\varepsilon_0 > 0\) such that for every \(0 < \varepsilon < \varepsilon_0\) and every continuous function \(f_n : \mathbb{R}^2 \rightarrow [0,1]\) such that
	\[
		\supp f_n \subset [-n^\varepsilon, n^{\varepsilon}]^2, \quad \||\nabla f_n| \|_\infty \leq n^{\varepsilon},
	\]
	there is a constant \(\kappa > 0\), which does not depend on \(f_n\) such that
	\begin{equation} \label{eq:smalltuniversality}
		\left| \int_{\mathbb{R}^2} f_n(x,y) \rho^{(2)}_{\sqrt{n} B}(x,y) \, dx \, dy - \int_{\mathbb{R}^2} f_n(x,y) \rho^{(2)}_{\sqrt{n} G}(x,y) \, dx \, dy \right| \leq  n^{-\kappa}.
	\end{equation}
\end{proposition}

The stability/comparison argument which allows us to conclude Theorem \ref{thm:universality} from the above proposition is by now standard and omitted \cite{MR3699468, MR3719056}

As an initial reduction, we show that we can assume certain smoothness conditions about \(f_n\).
\begin{lemma}[Removal of higher-derivatives] \label{lem:smoothing}
	For any fixed integer \(m \geq 1\), for every \(f_n\) that satisfies the hypothesis of Proposition \ref{prop:smalltuniversality}, there exists a smooth \(f_{n,\delta} : \mathbb{R}^2 \rightarrow [0,1]\) such that
	\[
		\|f_{n,\delta} - f_n\|_\infty \leq C \delta n ^{\varepsilon},
	\]
	\[
		\supp f_{n,\delta}  \subset [-n^{\varepsilon} - \delta, n^{\varepsilon} + \delta]^2,
	\]
	\[
		\max_{1 \leq \nu \leq m} \| \partial^{\nu} f_{n,\delta} \|_\infty \leq C_m n^{\varepsilon} \delta^{1-|\nu|}
	\]
\end{lemma}

\begin{proof}
	This is a standard mollification procedure.  Choose a smooth, nonnegative radial function \(\phi\) supported in \([-1,1]^2\) with \(\int \phi = 1\).  Now, set
	\[
		\phi_{\delta}(u) = \delta^{-2} \phi(u/\delta) \text{ and } f_{n,\delta} = f_n * \phi_\delta.
	\]
	The above properties are easily verified.
\end{proof}

\begin{remark}
	Setting \(\delta = n^{-6 \varepsilon}\), say, allows us to replace \(f_n\) in \eqref{eq:smalltuniversality} by \(f_{n,\delta}\) in the conclusion and therefore, we can assume that \(\|\partial f_{n}\|_{\infty} = n^{O(\varepsilon)}\) for any \(|\nu| \leq m\) for any fixed \(m\).  \(m\) will be chosen large enough to dominate the Fourier tail sum later.  Therefore, for the remainder of the proof we may assume
	\[
		\supp f_n \subset [-n^{c_f}, n^{c_f}]^2, \quad \max_{|\nu| \leq M_0} \|\partial^{\nu} f_n\|_\infty \leq n^{c_f}, \quad c_f = C_{M_0} \varepsilon.
	\]
\end{remark}
\subsection{Homogenization}
Choose exponents
\[
	\tau + \sigma < \omega_0 < 1 - \sigma - 2 \tau, \quad 0 < \omega_1 < \omega_0/3
\]
and set
\[
	t_0 = n^{-1 + \omega_0}, \quad t_1 = n^{-1 + \omega_1}.
\]
We will be interested in \(t = t_0 + t_1\).  Fix \(|E| \leq q n^{-\tau}\) and let \(i_0\) be the index for which \(\gamma_{i_0}(t_0 + t_1)\) is closest to \(E\).

Define
\[
	b = \gamma_{i_0}(t_0), \quad a_0 = \frac{\rho_{fc, t_0}(b)}{\rho_{sc}(0)},
\]
and the rescaled process
\[
	\hat{x}_i(s) = a_0(x_i(s/a_0^2) - b), \quad \hat{t}_\ell = a_0^2 t_\ell \quad (\ell = 0,1).
\]
With this renormalization and shift, \(\hat{x}_i\) is again a Dyson Brownian motion starting from \(a_0 (V - b)\) and
\[
	\hat{\rho}_{fc, \hat{t}_0}(0) = \rho_{sc}(0), \quad \hat{\gamma}_{i_0}(\hat{t}_0) = 0.
\]
Regularity is only affected by constants, so the rescaled initial data is \((c_1 n^{-1 + \tau}, c_2 n^{-\tau})\)-regular for some constants \(c_1, c_2 > 0\).  Thus, we can apply Proposition \ref{prop:homogenization} with the same exponents \(\tau, \sigma\) after adjusting the regularity bounds by harmless constants.

Let \(p(r) = \zeta(r, \hat{t}_1)\). By Proposition \ref{prop:rigidity} and Lemma \ref{lem:kernelestimates}, the homogenization formula can be written, uniformly for \(|i|\leq n^{\omega_1/2}\) as
\begin{equation} \label{eq:rescaledhomogenization}
	n(\hat{x}_{i_0+i} (\hat{t}_0 + \hat{t}_1) - \hat{\gamma}_{i_0}(\hat{t}_0 + \hat{t}_1)) = n y_{n/2 + i} (\hat{t}_1) + \zeta_x - \zeta_y + O(n^{-c_1}),
\end{equation}
for some \(c_1 > 0\).  Here \(y\) is an independent GOE Dyson Brownian motion and
\[
	\zeta_x = \sum_j \left[ \Phi(a_0(x_j(t_0) - b)) - \Phi(a_0(\gamma_j(t_0)- b))\right],
\]
\[
	\zeta_y = \sum_j [\Phi(y_j(0)) - \Phi(\gamma_j^{sc})]
\]
where
\[
	\Phi(r) = \int_0^r \chi_1\left( \frac{s}{t_1 n^{2 \omega_1/300}} \right) p(s) \, ds.
\]
The cutoff function \(\chi_1\) equals one on \([-1,1]\) and vanishes outside \([-2,2]\).  Rigidity implies that with overwhelming probability,
\begin{equation} \label{eq:zetabounds}
	|\zeta_x| + |\zeta_y| \leq n^\varepsilon
\end{equation}
for every fixed \(\varepsilon > 0\).  Finally, we define the displacement
\[
	\Delta = n a_0 (E - \gamma_{i_0}(t_0 + t_1)).
\]
Since \(i_0\) is chosen to be nearest to the classical location, \(|\Delta| \leq C\).

We also need the following elementary consequence of regularity.

\begin{lemma} \label{lem:densityfactor}
	There is a constant \(c_a > 0\) such that
	\[
		|a_0 - a_{E,t}| \leq n^{-c_a}.
	\]
\end{lemma}
\begin{proof}
	In the bulk, the Stieltjes transform of the free convolution satisfies
	\[
		|\partial_z m_{fc,s}(z)| \leq \frac{C}{s + \Im z}
	\]
	as well as the complex Burgers equation \(\partial_s m_{fc,s} = m_{fc,s} \partial_z m_{fc,s}\) \cite[Appendix A]{MR3914908}.  Thus, with an arbitrarily small \(\varepsilon\),
	\[
		\partial_E \rho_{fc,s}(E)| + |\partial_s \rho_{fc,s}(E)| \leq \frac{C n^\varepsilon}{s}.
	\]
	In the bulk, the velocity of the classical locations have the same polynomial bound so
	\[
		|b-E| \leq C n^{\varepsilon} t_1 + \frac{C}{n}.
	\]
	We can therefore conclude that
	\[
		|\rho_{fc,t_0}(b) - \rho_{fc, t_0 + t_1}(E) | \leq C n^\varepsilon \left( \frac{t_1}{t_0} + \frac{1}{n t_0} \right).
	\]
	Since \(\omega_1 < \omega_0/3\), the right-hand side is a negative power of \(n\).  Dividing by \(\rho_{sc}(0)\) proves the claim.
\end{proof}

Note that \eqref{eq:rescaledhomogenization} implies that
\begin{equation} \label{eq:condition1}
	n a_0(x_{i_0 + i}(t_0 + t_1) - E) = n y_{n/2 + i}(\hat{t}_1) - \Delta + \zeta_x - \zeta_y + O(n^{-c_1})
\end{equation}
and
\begin{equation} \label{eq:condition2}
	n a_0 (x_{i_0+j}(t_0 + t_1) - x_{i_0 + i}(t_0 + t_1)) = n (y_{n/2 + j}(\hat{t}_1) - y_{n/2 + i}(\hat{t}_1)) + O(n^{-c_1}).
\end{equation}

\subsection{Fourier Reduction}
Assume that \(f= f_n\) satisfies the stronger derivative conditions above.  Define \(g\) by
\[
	g(u, v-u) = f(u,v).
\]
\begin{lemma} \label{lem:ftog}
	If \(\supp f \subset [-n^{c_f}, n^{c_f}]^2\) then
	\[
		\supp g \subset [-n^{c_f}, n^{c_f}] \times [-2n^{c_f}, 2 n^{c_f}]
	\]
	and
	\[
		\|g\|_{Lip} \leq 4 \|f\|_{Lip}.
	\]
\end{lemma}
\begin{proof}
	The statement about the support follows from \(|v-u| \leq |u| + |v|\).  For the Lipschitz norm bound, we simply observe that
	\[
		|g(u,r) - g(u',r')| = |f(u, u+r) - f(u', u'+r')| \leq \|f\|_{Lip} (2 |u-u'| + |r- r'|).
	\]
\end{proof}

By rigidity of the eigenvalues, up to an error of \(n^{-D}\), only \(|i|, |j| \leq n^{\delta_R}\) contribute to the summations above assuming \(\delta_R > c_f\) is small enough.  Combining \eqref{eq:condition1} and \eqref{eq:condition2} with Lemma \ref{lem:ftog}, we obtain that 
\begin{align}
	\mathcal{S}_x(g) & := \sum_{i \neq j}  \E g(n a_0 (x_i(t) - E), n a_0(x_j(t) - x_i(t))) \nonumber                                                                                                           \\
	                 & = \sum_{|i|, |j| \leq n^{\delta_R}} \E g(n y_{n/2 + i}(\hat{t}_1) - \Delta + \zeta_x - \zeta_y, n(y_{n/2+j}(\hat{t}_1) - y_{n/2 + i}(\hat{t}_1))) + O(n^{-c_2}). \label{eq:Sxdefinition}
\end{align}
The \(x_{i}(t_0)\) are distributed as the eigenvalues of
\[
	V + \sqrt{t_0} W \overset{d}{=} V + \sqrt{t_0 - t_3} W + \sqrt{t_3} W' =: \hat{V} + \sqrt{t_3} W',
\]
where \(W\) and \(W'\) are independent GOE matrices and \(t_3 = n^{-1+\omega_3}\) and \(\omega_1 < \omega_3 < 2 \omega_1\). We fix \(\omega_3 = 9 \omega_1/5\) for concreteness.
We introduce \(z\), which is an independent DBM process with initial data from the GOE ensemble and independent of \(x\) and \(y\).  We also define its corresponding mesoscopic linear statistic
\[
	\zeta_z := \sum_j \Phi(z_j(0)) - \Phi(\gamma_j^{sc}).
\]

We calculate
\[
	|\psi(\lambda)| = \left|\E [e^{i \lambda \zeta_x}]\right| = \left| \E \left[ \E \left[ e^{i \lambda \zeta_x} | \hat{V}\right]\right]\right|.
\]
The matrix \(\hat{V}\) is \((c_1 n^{-1 + \tau}, c_2 n^{-\tau})\)-regular with overwhelming probability for \( 0 < q < 1\).  By our choice of \(\omega_3\) we can invoke the impressive calculation in \cite[(2.49)]{MR3914908}  and conclude that with overwhelming probability,
\begin{equation} \label{eq:characteristicfunctionestimate}
	\left| \E \left[ e^{i \lambda \zeta_x}|\hat{V} \right] \right| \leq e^{-c_x \lambda^2 \log(n)} + n^{-c_3}, \quad |\lambda| \leq n^{c_3}.
\end{equation}
For some constants \(c_3, c_x > 0\) and for the GOE statistic \(\zeta_z\),
\begin{equation} \label{eq:characteristiczetaz}
	\E e^{i \lambda \zeta_z} = \exp(- c_z \lambda^2 \log n + i \lambda b_n) + O(n^{-c_5}),
\end{equation}
see \cite[Section 6 and 7.1.3]{MR3914908}.
Let \(\hat{g}(\lambda, r)\) be the Fourier transform in the first variable.  Now, we choose \(0 < \delta_F < 1\) and \(\chi_2 \in C^\infty_c(\mathbb{R})\) with \(\chi_2 = 1\) on \([-\delta_F/2, \delta_F/2]\) and \(\chi_2 = 0\) outside of \([-\delta_F, \delta_F]\).  Define
\[
	\hat{g}_1(\lambda, r) = \chi_2(\lambda) \hat{g}(\lambda, r).
\]

\begin{lemma}[Fourier decay] \label{lem:fourierdecay}
	For every integer \(0 \leq M \leq M_0\) and every \(\alpha \geq 0\),
	\begin{equation} \label{eq:fourierdecay1}
		|\hat{g}(\lambda, r)| \leq \frac{C_Mn^{C_M c_f}}{1 + |\lambda|^M},
	\end{equation}
	\begin{equation} \label{eq:fourierdecay2}
		|\partial_u^\alpha g_1(u,r)| \leq C_{M,\alpha} \delta_F^\alpha n^{C_M c_f} (1 + |u|)^{-M}.
	\end{equation}
\end{lemma}
\begin{proof}
	These are basic consequences of the identity \[x^{n_1} (\partial_x)^{n_2} g(x, r) = \int \frac{i^{n_1 + n_2}}{2 \pi} (\partial_{\lambda})^{n_1} [\lambda^{n_2} \hat{g}(\lambda, r)]e^{i \lambda x} \, d \lambda.\]
\end{proof}

We will use \eqref{eq:characteristicfunctionestimate} for the region \(\delta_F/2 \leq |\lambda| \leq n^{\varepsilon}\) and Lemma \ref{lem:fourierdecay} for \(|\lambda| \geq n^{\varepsilon}\).
First, we deal with a minor normalization issue as we are using the additive rather than Ornstein-Uhlenbeck flow.

\begin{lemma}\label{lem:normalization}
	Set \(r_n = \sqrt{1 + \hat{t}_1}\) so that \(z(\hat{t}_1)\) is equal in distribution to \(r_n z(0)\).  There is \(c_{var}\) such that uniformly for \(\alpha \geq 0\) and \(|s| \leq 3n^{\delta_R}\),
	\begin{equation} \label{eq:zdifference}
		\left|\sum_{i \neq j} \E(\partial_1^\alpha)g_1(nz_i(\hat{t}_1) + s, n(z_j(\hat{t}_1) - z_i(\hat{t}_1))) - \sum_{i \neq j} \E(\partial_1^\alpha)g_1(nz_i(0) + s, n(z_j(0) - z_i(0))) \right| \leq C_M \delta_F^\alpha n^{-c_{var}}.
	\end{equation}
	The same estimate holds for \(g\) instead of \(\partial_1^\alpha g_1\) without the factor of \(\delta_F^{\alpha}\).
\end{lemma}
\begin{proof}
	We have that \(|r_n-1| = O(\hat{t}_1) = O(n^{-1 + \omega_1})\).  By rigidity and \eqref{eq:fourierdecay2}, for any fixed negative exponent for the error, it suffices to retain the indices \(|i - n/2|, |j-n/2| \leq n^{\delta_R + o(1)}\).  On this event,
	\[
		|nz_i(0)| \leq n^{\delta_R + o(1)}, \quad |n(z_j(0) - z_i(0))| \leq n^{\delta_R + o(1)}.
	\]
	Applying the mean value theorem in both arguments along with \eqref{eq:fourierdecay2}, bounds the difference in \eqref{eq:zdifference} by
	\[
		C_M \delta_F^\alpha n^{-1 + \omega_1 + 3 \delta_R + C_{M_0} c_f + o(1)}.
	\]
	The same argument can be applied to \(g\).
\end{proof}

We write \(z_i := z_i(0)\) and define
\[
	\mathcal{S}_z(g) := \sum_{i \neq j} \E g(nz_i, n (z_j - z_i)).
\]
The Fourier-cutoff argument applied to \eqref{eq:Sxdefinition} and to the analogous homogenization formula for \(z(\hat{t}_1)\), followed by Lemma \ref{lem:normalization} gives a constant \(c_4 > 0\) such that
\begin{equation} \label{eq:cutoffcomparison}
	\mathcal{S}_x(g) = \E F(\zeta_x) + O(n^{-c_4}), \quad \mathcal{S}_z(g) = \E F(\zeta_z) + O(n^{-c_4})
\end{equation}
where
\begin{equation} \label{eq:definitionofF}
	F(s) := \sum_{|i|,|j| \leq n^{\delta_R}} \E_y g_1(n y_{n/2 + i}(\hat{t}_1) - \Delta + s - \zeta_y, n(y_{n/2 + j}(\hat{t}_1) - y_{n/2+ i}(\hat{t}_1))).
\end{equation}
Since we have \eqref{eq:zetabounds} and \(|\Delta| \leq C\), 	it remains to show that \(F\) is approximately constant on a small mesoscopic interval.

\subsection{Reverse Heat Flow and Reduction to GOE Translation Invariance}

For \(h \in \mathbb{R}\), let
\[
	F_h(s) := F(s+h) - F(s).
\]
For \(\alpha \geq 0\), let \(F^{(\alpha)}\) be the definition in \eqref{eq:definitionofF} with \(g_1\) replaced by \(\partial_1^\alpha g_1\) and set
\[
	F_h^{(\alpha)}(s) = F^{(\alpha)}(s+h) - F^{(\alpha)}(s).
\]
We will need the following fact about the GOE to implement the reverse heat-flow argument.
\begin{lemma}[Mesoscopic GOE translation estimate] \label{lem:GOEtranslationestimate}
	There exists \(c_G > 0\) such that for every \(\alpha \geq 0\),
	\[
		\left| \sum_{i \neq j} \E(\partial_1^\alpha g_1)(nz_i + s + h, n(z_j - z_i)) - \sum_{i \neq j} \E(\partial_1^\alpha g_1)(nz_i + s , n(z_j - z_i))  \right| \leq C_M \delta_F^\alpha n^{-c_G}
	\]
	for \(|s|, |h| \leq n^{\delta_R}\) for sufficiently small \(c_f\) and \(\delta_R\).
\end{lemma}

The proof is a consequence of Theorem \ref{thm:goe-kernel-limit} and is the content of subsection \ref{subsec:derivativeestimate}.

Define an auxiliary Gaussian random variable \(Z_n \sim \mathcal{N}(b_n, 2 c_z \log n)\), independent of all matrix and DBM variables.  Recall that
\[
	\E e^{i \lambda Z_n} = \exp(-c_z \lambda^2 \log n + i \lambda b_n),
\]
which is the leading term of \eqref{eq:characteristiczetaz}.

\begin{lemma}[Derivative Estimate]\label{lem:derivativeestimate}
	There is a \(c_5 > 0\) such that for every integer \(1 \leq M \leq M_0\),
	\[
		\E|F_h^{(\alpha)} (s + \zeta)| \leq C_M \delta_F^\alpha n^{2 \delta_R} (n^{-c_G} + n^{-c_3} + n^{-c_4} + n^{-M \delta_R})
	\]
	for \(|s|,|h| \leq 5 n^{\delta_R}/2\).
\end{lemma}

\begin{proof}
	We define
	\[
		\mathcal{T}_\alpha (s) := \sum_{i \neq j} \E(\partial_1^\alpha g_1)(n z_i + s, n(z_j - z_i)).
	\]
	Lemma \ref{lem:GOEtranslationestimate} tells us that
	\[
		|\mathcal{T}_\alpha(s + h) - \mathcal{T}_\alpha(s)| \leq C_M \delta_F^\alpha  n^{-c_G}.
	\]
	The estimate \eqref{eq:fourierdecay2} allows us to restrict our attention to \(|i|,|j| \leq n^{\delta_R}\) at a cost of \(C_M \delta_F^\alpha n^{-M \delta_R}\).  Lemma \ref{lem:normalization} replaces the GOE sum by the sum at time \(\hat{t}_1\).  Applying the homogenization to \(z\) and \(y\) gives
	\[
		\left| \E F_h^{(\alpha)} (s + \zeta_z)\right| \leq C_M (n^{-c_G} + n^{-c_{var}} + n^{-c_3} + n^{-M \delta_R}).
	\]
	Finally, the function \(s \rightarrow F_h^{(\alpha)}(s)\) has Fourier transform with support in \(|\lambda| \leq \delta_F/2\).  Fourier inversion along with \eqref{eq:characteristiczetaz} imply that
	\[
		\left| \E F_h^{(\alpha)}(s + \zeta_z) - \E F_h^{(\alpha)}(s + Z_n) \right| \leq C_M \delta_F^\alpha n^{2 \delta_R + C_1 c_f - c_5}.
	\]
	Combining the last two equations proves the claim.
\end{proof}
We now prove a key heat-flow identity.
\begin{lemma}
	Let \(\xi_n := Z_n - b_n \sim \mathcal{N}(0, 2 c_z \log n)\).  For every \(|s_0|, |h| \leq n^{\delta_R}/2\),
	\begin{equation} \label{eq:powerseries}
		F_h(s_0) = \sum_{k=0}^\infty \frac{(-c_z \log n)^k}{k!} \E F_h^{(2k)}(s_0 + \xi_n) = \sum_{k=0}^\infty \frac{(-c_z \log n)^k}{k!} \E F_h^{(2k)} (s_0 - b_n + Z_n).
	\end{equation}
	This series is absolutely convergent.
\end{lemma}

\begin{proof}
	The function \(F_h\) has Fourier transform supported in \(|\lambda| \leq \delta_F/2\).  Using the convention that
	\[
		F_h(s) = \frac{1}{2 \pi} \int_\mathbb{R} \hat{F}_h(\lambda) e^{i \lambda s}\, d\lambda.
	\]
	Then
	\[
		\E F_h^{(2k)}(s_0 + \xi_n) = \frac{1}{2\pi} \int (i \lambda)^{2k} \hat{F}_h(\lambda) e^{i \lambda s_0} e^{-c_z \lambda^2 \log n} \, d \lambda.
	\]
	After multiplying by \((-c_z \log n)^k/k!\), we have
	\[
		e^{-c_z \lambda^2 \log n} \sum_{k=0}^\infty \frac{(c_z \lambda^2 \log n)^k}{k!} = 1.
	\]
	Term-wise integration is justified by compact support of the Fourier transform and the result is \(F_h(s_0)\).  This also establishes absolute convergence.
\end{proof}

Fix
\[
	c_* := \min\{c_G, c_{var}, c_3, c_5\}.
\]
Since \(|b_n| \leq n^{\delta_R/100}\), Lemma \ref{lem:derivativeestimate} applies to the power series expansion \eqref{eq:powerseries}.  This yields 
\begin{equation} \label{eq:Fhbound}
	|F_h(s_0)| \leq C n^{c_z \delta_F^2 + 2 \delta_R + C_1 c_f} (n^{-c_G} + n^{-c_{var}} + n^{-c_3} + n^{-c_5} + n^{-M \delta_R}).
\end{equation}
Now, fix an \(\eta \in (0, \min\{\varepsilon_G/4, 1/200\})\). Take \(c_f\) and \(\delta_R\) small compared to \(\eta\) so that the construction in Subsection \ref{subsec:derivativeestimate} gives a fixed \(c_G > 0\).  Next, choose \(\delta_F >0\) so that \(c_z \delta_F^2 < c_*/10\).  Shrinking \(c_f\) and \(\delta_R\) if necessary to ensure that \(2 \delta_R + C_1 c_f < c_*/10\) and so that the Fourier-cutoff comparison in \eqref{eq:cutoffcomparison} has a positive exponent \(c_4\).  Finally, we choose an integer \(1 \leq M \leq M_0\) large enough that \(M \delta_R > c_* + 10\), taking \(M_0\) sufficiently large in Lemma \ref{lem:smoothing}.  \eqref{eq:Fhbound} then provides constants \(\beta > 0\) and \(C > 0\) such that
\begin{equation} \label{eq:stabilityF}
	|F(s+h) - F(s)| \leq C n^{-\beta}, \quad |s|,|h| \leq n^{\delta_R}/2.
\end{equation}
On the overwhelming probability event that \(|\zeta_x|, |\zeta_y|, |\zeta_z| \leq n^{\varepsilon}\), we choose \(\varepsilon < \delta_R/4\).
Then, with \(s = \zeta_z\) and \(h = \zeta_x - \Delta - \zeta_z\), we have both \(|s|\) and \(|h|\) are bounded by \(n^{\delta_R}/2\) so \eqref{eq:stabilityF} yields
\[
	|F(\zeta_x - \Delta) - F(\zeta_z)| \leq C n^{-\beta}.
\]
Combining this with \eqref{eq:cutoffcomparison} proves that
\[
	\mathcal{S}_x(g) - \mathcal{S}_z(g)| \leq C n^{-\beta}.
\]
Lemma \ref{lem:densityfactor} allows us to replace \(a_0\) by \(a_{E,t}\) which changes each argument by at most \(n^{-c_a+\delta_R+o(1)}\).  The Lipschitz bound and the at most \(n^{2 \delta_R + o(1)}\) contributing ordered pairs gives a total error of \(O(n^{-c_a  + c_f + 3 \delta_R + o(1)}) = O(n^{-c})\) after adjusting \(c_f\) and \(\delta_R\) one final time.  The definition of correlation function and the fact that
\[
	\sqrt{n} B = n a_{E,t}(H_t - E)
\]
shows that undoing the change of variables in Lemma \ref{lem:ftog} gives
\[
	\left| \int f_n \rho^{(2)}_{\sqrt{n}B} - \int f_n \rho_{\sqrt{n} G}^{(2)} \right| \leq C n^{-\beta}
\]
completing the proof of Proposition \ref{prop:smalltuniversality}.

\subsection{Proof of Lemma \ref{lem:GOEtranslationestimate}} \label{subsec:derivativeestimate}
Recall that
\[
	\mathcal{T}_\alpha (s) := \sum_{i \neq j} \E (\partial_1^\alpha g_1)(nz_i + s, n(z_j - z_i)).
\]
The points \(n z_i\) have two-point correlation function \(\rho_{\sqrt{n} G}^{(2)}\) so
\[
	\mathcal{T}_\alpha (s) = \int (\partial_1^\alpha g_1)(u+s, v-u) \rho_{\sqrt{n} G}^{(2)}(u,v) \, du dv.
\]
Fix an \(\eta\) such that
\begin{equation} \label{eq:etadef}
	\max \{c_f, \delta_R\} < \eta < \frac{\varepsilon}{4}, \quad \eta + C_0 c_f < 1/100,
\end{equation}
where \(C_0\) is the constant in Lemma \ref{lem:fourierdecay}.  Let \(\chi \in C_c^\infty(\mathbb{R})\) equal to one on \([-1,1]\) and equal to zero outside of \([-2,2]\).  By \eqref{eq:fourierdecay2}, rigidity of the eigenvalues of the GOE and a union bound with the at most \(n^2\) ordered pairs, for any fixed \(D > 0\),
\[
	\mathcal{T}_\alpha (s) = \int H_{\alpha,s}(u,v) \rho_{\sqrt{n} G}^{(2)}(u,v)\, du dv + O(n^{-D})
\]
where
\[
	H_{\alpha,s}(u,v) := \chi\left(\frac{u}{n^{\eta}} \right) (\partial_1^\alpha g_1)(u+s, v-u).
\]
The second variable of \(g_1\) is supported on \(|v-j| \leq 2 n^{c_f}\).  Thus, the support of \(H_{\alpha,s}\) lies in
\[
	|u| + |v| \leq n^{\varepsilon_G}
\]
for \(|s| \leq n^{\delta_R}\).  We can symmetrize \(H_{\alpha, s}\) by defining
\[
	H_{\alpha,s}^{sym}(u,v) = \frac{1}{2} (H_{\alpha,s}(u,v) + H_{\alpha, s}(v,u))
\]
which doesn't change the ordered pair sum or the integral against the two-point measure.  We can now apply Corollary \ref{cor:sinecomparison} to deduce that
\[
	\mathcal{T}_\alpha (s) = \int H_{\alpha,s}(u,v) \rho_{sine,1}^{(2)}(u,v) \, du dv + O(n^{-1/100} \|H_{\alpha,s}\|_1) + O(n^{-D}).
\]
The support of the Fourier transform and the size of the truncation window imply that
\[
	\|H_{\alpha, s}\|_1 \leq C \delta_F^\alpha n^{\eta + C_0 c_f}.
\]
Observe that the sine process is translation invariant, i.e.
\[
	\rho_{sine, 1}^{(2)} (u+r, v+r) = \rho_{sine,1}^{(2)}(u,v)
\]
for all \(r \in \mathbb{R}\).
Again by Lemma \ref{lem:fourierdecay} and our choice of \(M_0\), we can remove the cutoff in the sine integral at the cost of \(O(n^{-D})\).  The change of variables \((u,v) \rightarrow (u+s, v+s)\) then shows that
\[
	\int (\partial_1^\alpha g_1)(u+s, v-u) \rho_{sine,1}^{(2)}(u,v), du dv
\]
is independent of \(s\).  Thus, for \(|s|, |h| \leq n^{\delta_R}\),
\[
	|\mathcal{T}_\alpha (s+h) - \mathcal{T}_\alpha(s)| \leq C \delta_F^\alpha n^{-1/100 + \eta + C_0 c_f} + O(n^{-D}).
\]
Finally, by \eqref{eq:etadef},
\[
	c_G := 1/100 - \eta - C_0 c_f > 0,
\]
which completes the proof of the lemma.

\bibliographystyle{abbrv}
\bibliography{symmetricgapbib}

\end{document}